\documentclass[10pt,reqno]{amsart}
\usepackage{amssymb,mathtools,bm,mathrsfs}
\usepackage{microtype,booktabs,enumitem,array,tabularx}
\usepackage[hidelinks]{hyperref}
\makeatletter
\renewcommand{\subsubsection}{\@startsection{subsubsection}{3}{\z@}%
  {.85\baselineskip\@plus.2\baselineskip\@minus.15\baselineskip}%
  {.35\baselineskip}{\normalfont\bfseries}}
\makeatother
\newcommand{\topicheading}[1]{%
  \par\addvspace{.65\baselineskip}%
  \noindent\textbf{#1}\par\nobreak\smallskip\noindent\ignorespaces}
\allowdisplaybreaks[2]
\newtheorem{theorem}{Theorem}[section]
\newtheorem{proposition}[theorem]{Proposition}
\newtheorem{lemma}[theorem]{Lemma}
\newtheorem{corollary}[theorem]{Corollary}
\theoremstyle{definition}
\theoremstyle{remark}\newtheorem{remark}[theorem]{Remark}
\newcommand{\R}{\mathbb R}
\newcommand{\C}{\mathbb C}
\newcommand{\Hh}{\mathcal H}
\newcommand{\calK}{\mathcal K}
\newcommand{\DD}{\mathsf D}
\newcommand{\WW}{\mathsf W}
\newcommand{\CC}{\mathsf C}
\newcommand{\PP}{\mathsf P}
\newcommand{\e}{\varepsilon}

\newcommand{\norm}[1]{\lVert #1\rVert}
\newcommand{\abs}[1]{\lvert #1\rvert}

\newcommand{\Tr}{\mathcal T_{\mathbb H}}
\newcommand{\dsx}{\partial_{s|x}}
\newcommand{\dsy}{\partial_{s|y}}

\title[Sharp decay and $L^2$ growth for scalar Dirac--wave]{Sharp decay, uniform physical energies, and $L^2$ growth in the three-dimensional scalar Dirac--wave system}
\author[Y. Zang]{Yunlong Zang}
\address{School of Mathematics, Yangzhou University, Yangzhou 225002, China}
\email{zangyunlong12@mails.ucas.ac.cn}
\date{}
\hypersetup{pdftitle={Sharp decay, uniform physical energies, and L2 growth in the three-dimensional scalar Dirac-wave system},pdfauthor={Yunlong Zang},pdfsubject={Scalar Dirac-wave system and massive scalar-pseudoscalar null structures},pdfkeywords={Scalar coupling in massive Dirac-wave systems, hyperboloidal spinorial current, first-order normal form, massive null structure}}
\begin{document}
\begin{abstract}
We study the three-dimensional scalar Dirac--wave system with a massive spinor and a massless boson. For sufficiently small smooth compactly supported Cauchy data, we establish global existence, loss-free decay $|\psi|\lesssim\varepsilon t^{-3/2}$ and $|\phi|\lesssim\varepsilon t^{-1}$, uniform high-order translation energies of the Dirac field, and uniform differentiated energies of the commuted wave. The key construction combines an exact hyperboloidal spin frame with a first-order tangential normal form that eliminates the leading off-diagonal tangential term while retaining the scalar potential as a unitary phase. This leads to a coupled charge--conformal-energy hierarchy. Here loss-free refers to the stated time decay without a light-cone ratio loss and to the uniform physical-energy bounds, not to optimal initial regularity. The wave scatters in high-order differentiated energy, but its zero-order norm can grow: we derive an explicit retarded formula for the timelike profile $w_\infty$, prove $t\phi(t,t\,\cdot)\to w_\infty$ in $L^2$, and construct a fixed compact-data family with zero initial wave for which $\varepsilon^{-2}w_{\infty,\varepsilon}$ has a nonzero strong $L^2$ limit as $\varepsilon\downarrow0$, yielding sharp $t^{1/2}$ norm growth; the limiting free source for this family is an explicit nonnegative Fourier density. The profile also governs a local logarithmic spinor phase. Finally, an exact axial-current identity separates the bounded pseudoscalar contribution to the zero-order wave norm under suitable decay hypotheses. The uniform spinorial bounds concern translations, not arbitrary Lorentz words; the argument identifies a low-frequency obstruction to the full uniform estimate while preserving differentiated physical energies.
\end{abstract}
\maketitle

\section{Introduction}
Scalar coupling of a massive Dirac field to a massless wave entails two distinct long-time questions. The first is global stability in the natural differentiated energy spaces. The second is whether undifferentiated wave norms and higher commuted charges also remain bounded. Along timelike rays the expected wave potential is of order $t^{-1}$, just slow enough to accumulate a logarithmic phase in the massive spinor. Moreover, a nonoscillatory component of the quadratic Dirac source can force a wave field with nonzero amplitude of order $t^{-1}$ across a region of volume $t^3$. This suggests that a uniform $L^2$ bound for the wave itself may fail even when its differentiated energy is controlled.

The aim of this paper is to distinguish these phenomena within a single forward Cauchy theory. We derive uniform physical energies and the stated sharp time-decay bounds through a genuinely first-order hyperboloidal normal form, then recover the precise wave growth from the same estimates. The comparison with pseudoscalar coupling clarifies which part of the Dirac algebra is responsible for the difference.

\subsection{Model, hypotheses and notation}
Let $g=\operatorname{diag}(-1,1,1,1)$ and $\Box=-\partial_t^2+\Delta_x$. We fix Dirac matrices satisfying
\begin{equation}\label{eq:clifford}
 \{\gamma^\mu,\gamma^\nu\}=-2g^{\mu\nu}I_4,
 \qquad (\gamma^0)^\dagger=\gamma^0,\quad (\gamma^a)^\dagger=-\gamma^a.
\end{equation}
Set $\beta=\gamma^0$, $\alpha^a=\gamma^0\gamma^a$, and $\bar z=z^\dagger\beta$, where $\dagger$ denotes the conjugate transpose. Repeated Greek indices range over $0,1,2,3$ and repeated spatial indices over $1,2,3$, with the Einstein convention for contracted indices. In identities specifying a component (such as $L_a$, $V^a$ or $\Gamma_a$), the displayed free spatial index is fixed, with no sum over that index. In particular,
\[
 \beta^2=I_4,\quad (\alpha^a)^\dagger=\alpha^a,\quad
 \{\alpha^a,\beta\}=0,\quad \{\alpha^a,\alpha^b\}=2\delta_{ab}I_4.
\]
The scalar-coupling system is
\begin{equation}\label{eq:model}
\boxed{\quad\begin{cases}
 -i\gamma^\mu\partial_\mu\psi+\psi=\phi\psi,\\
 -\Box\phi=\bar\psi\psi,
\end{cases}\qquad (t,x)\in[2,\infty)\times\R^3,\quad}
\end{equation}
where $\phi$ is real-valued and $\psi:\R^{1+3}\to\C^4$. Initial values at $t=2$ are $(\psi_0,\phi_0,\phi_1)=(\psi,\phi,\partial_t\phi)|_{t=2}$ with $\phi_0,\phi_1$ real. We assume smooth compactly supported data satisfying
\begin{equation}\label{eq:data}
 \operatorname{supp}(\psi_0,\phi_0,\phi_1)\subset\{\abs x\le1\},\qquad
 \norm{\psi_0}_{H^{N+2}}+\norm{\phi_0}_{H^{N+3}}+
 \norm{\phi_1}_{H^{N+2}}\le\e.
\end{equation}
The two spare derivatives in \eqref{eq:data} allow pointwise control of the Cauchy jets on the initial hyperboloid. Throughout $N\ge14$ is an integer and
\begin{equation}\label{eq:delta}
 0<\delta<\frac1{4N^2},\qquad a_p=p^2\delta\quad(0\le p\le N).
\end{equation}
Write $r=\abs x$, $s=\sqrt{t^2-r^2}$, $\eta=s/t$, and $\Hh_s=\{t^2-r^2=s^2,t>0\}$. Fields lie in the cone
\begin{equation}\label{eq:cone}
 \calK=\{t\ge2,\ r\le t-1\},\qquad
 s\le t\le (s^2+1)/2,\qquad r\le(s^2-1)/2\quad\text{on }\calK.
\end{equation}
We use translations, Lorentz boosts and rotations $Z=\{\partial_\mu,L_a,\Omega_{ab}:a<b\}$ (four translations, three boosts and three rotations), with
\begin{equation}\label{eq:boost}
 L_a=t\partial_a+x_a\partial_t,\quad \Omega_{ab}=x_a\partial_b-x_b\partial_a,
 \quad\widehat L_a=L_a-\tfrac12\alpha^a,
 \quad\widehat\Omega_{ab}=\Omega_{ab}-\tfrac12\gamma^a\gamma^b.
\end{equation}
The modified translations are the ordinary translations, and the modified fields commute with the free massive Dirac operator. For an ordered word $I=(i_1,\ldots,i_p)$ in the ten generators, write $Z^I=Z_{i_1}\cdots Z_{i_p}$, $\widehat Z^I=\widehat Z_{i_1}\cdots\widehat Z_{i_p}$, and $|I|=p$; the empty word denotes the identity. The notation $J+L\sim I$ denotes complementary order-preserving subwords of $I$. If identical pairs are collected, their multiplicities are denoted by $c_{IJL}$; hence $|J|+|L|=|I|$. This notation does not require the Lorentz fields to commute. A finite family norm, for example $\|Z^{\le p}F\|_{2,s}$, denotes the sum of the corresponding norms. The convention $\lesssim_N$ means a constant depending only on $N$; constants without a subscript may depend on the fixed $N,\delta$ unless uniformity is explicitly asserted. Here $H^k$ and $\dot H^k$ are spatial Sobolev spaces, $\partial f$ denotes the family of four spacetime first derivatives, and an unqualified flat-slice $L^2$ norm uses $dx$. The variables $s,\eta$ are used inside the future timelike cone, and the fields are extended by zero outside their support. We use the following notation throughout: $v=x/t$, $y=x/s$, $u=t/s=\sqrt{1+|y|^2}$, so that $v=y/u$ and $\eta=u^{-1}$. The matrices $G=I_4-v_a\alpha^a$ and $Q=G^{1/2}$ denote the hyperboloidal current weight and its positive square root. The derivatives $\dsx$ and $\dsy$ are taken at fixed $x$ and fixed $y$, respectively. For a word $I$, $U_I=\widehat Z^I\psi$ denotes the commuted spinor, $A_I$ its rescaled spin-frame amplitude, and $\mathcal F_I$ its inhomogeneous commutator source; these are not the limiting scalar density $F_\infty$ of Section \ref{sec:asymptotic}. Uniform bounds below are uniform in time; the constants may depend on the indicated fixed parameters, but not on the time endpoint or the data size $\e$.

\subsection{Main results}
\begin{theorem}[Global stability and physical energies]\label{thm:main}
Fix $N\ge14$ and $\delta$ as in \eqref{eq:delta}. There exists $0<\e_0(N,\delta)\le1$ such that if smooth data satisfy \eqref{eq:data} with $0<\e<\e_0$, the Cauchy problem \eqref{eq:model} has a unique future-global smooth solution, and for $s\ge2$ and $0\le p\le N$ its commuted Dirac charge, standard wave energy and hyperboloidal conformal wave energy satisfy
\begin{equation}\label{eq:mainenergy}
 \DD_p(s)\lesssim_N\e s^{a_p},\qquad
 \WW_p(s)\lesssim_N\e,\qquad
 \CC_p(s)\lesssim_{N,\delta}\e+\e^2s^{\frac12+a_p}.
\end{equation}
Furthermore, on $\calK$,
\begin{equation}\label{eq:maindecay}
 |\psi(t,x)|\lesssim_{N,\delta}\e t^{-3/2},\qquad |\phi(t,x)|\lesssim_{N,\delta}\e t^{-1}.
\end{equation}
The following flat-slice bounds also hold:
\begin{equation}\label{eq:physical}
 \sup_{t\ge2}\left(\sum_{|\alpha|\le N}\|\partial^\alpha\psi(t)\|_2
 +\sum_{|I|\le N}\|\partial Z^I\phi(t)\|_2\right)\lesssim_{N,\delta}\e.
\end{equation}
Here $\alpha$ denotes ordinary spacetime translation multi-indices. The hyperboloidal quantities in \eqref{eq:mainenergy} are defined in Section \ref{sec:energies}.
\end{theorem}

\begin{theorem}[Wave scattering]\label{thm:scatter}
Under the hypotheses of Theorem \ref{thm:main} there exists a free real wave $\phi_{\mathrm{free}}$ with Cauchy state at $t=2$ in $(\dot H^1\cap\dot H^{N+1})\times H^N$ such that
\begin{equation}\label{eq:scatter}
 \|\nabla(\phi-\phi_{\mathrm{free}})(t)\|_{H^N}
 +\|\partial_t(\phi-\phi_{\mathrm{free}})(t)\|_{H^N}
 \lesssim_{N,\delta}\e^2 t^{-1/2}.
\end{equation}
The displacement in $\dot H^1\cap\dot H^{N+1}$ is represented by its $L^6$ representative. The estimate is convergence in differentiated energy, not in $L^2\times\dot H^{-1}$; no scattering assertion in an intermediate homogeneous Sobolev topology is made here.
\end{theorem}

\begin{theorem}[Timelike profile and obstruction to uniform wave $L^2$]\label{thm:obstruction}
Under the same hypotheses there exists a continuous function $w_\infty$ on $B_1=\{v:|v|<1\}$, with $\|w_\infty\|_{L^\infty(B_1)}\lesssim_{N,\delta}\e^2$, such that for every $0<\rho<1$,
\begin{equation}\label{eq:timelike}
 \sup_{|v|\le\rho}|t\phi(t,tv)-w_\infty(v)|\lesssim_{N,\delta,\rho}\e^2 t^{-1/2}
 \quad(t\text{ sufficiently large depending on }\rho).
\end{equation}
Extend $w_\infty$ by zero outside $B_1$ (no continuity at $\partial B_1$ is asserted). Then
\begin{equation}\label{eq:strong-rescaled}
 \lim_{t\to\infty}\|t\phi(t,t\,\cdot)-w_\infty\|_{L^2(\R^3)}=0.
\end{equation}
In particular,
\begin{equation}\label{eq:L2limit}
 \lim_{t\to\infty}t^{-1/2}\|\phi(t)\|_{L^2_x}=\|w_\infty\|_{L^2(B_1)}.
\end{equation}
For all solutions in this class,
\begin{equation}\label{eq:L2upper}
 \|\phi(t)\|_2\lesssim_{N,\delta}\varepsilon+\varepsilon^2t^{1/2}.
\end{equation}
There exist fixed smooth data $(\chi e_+,0,0)$ supported strictly inside the unit ball, with real $\chi$, $|e_+|=1$, $\beta e_+=e_+$ and $\int\chi\ne0$, such that the data $(\e\chi e_+,0,0)$ obey \eqref{eq:data}. Writing $w_{\infty,\e}$ for this family's profile, there is a fixed $w_{\rm lin}\in C(B_1)\cap L^2(B_1)$ with $w_{\rm lin}\ge0$ and $w_{\rm lin}(0)>0$, determined by the free Dirac evolution with initial spinor $\chi e_+$ and the retarded formula \eqref{eq:profile-int}. More precisely, its free source in the hyperboloidal coordinate $y=x/s$ is $F_{\rm lin}(y)=(2\pi)^{-3}|\widehat\chi(y)|^2$ for the Fourier convention of Section \ref{sec:asymptotic}; see \eqref{eq:free-source-explicit} and \eqref{eq:linear-wave-profile}. It satisfies
\begin{equation}\label{eq:small-profile-limit}
 \lim_{\e\downarrow0}\left\|\e^{-2}w_{\infty,\e}-w_{\rm lin}\right\|_{L^2(B_1)}=0,
 \qquad
 \lim_{\e\downarrow0}\e^{-2}\|w_{\infty,\e}\|_2=\|w_{\rm lin}\|_2>0.
\end{equation}
In particular $\|w_{\infty,\e}\|_2\ge c\e^2$ for all sufficiently small $\e$. For these solutions $\|\phi(t)\|_2\asymp\e^2t^{1/2}$ for all sufficiently large $t$ (the threshold may depend on $\e$). No scattering to a free wave in $L^2\times\dot H^{-1}$ is possible for this family. A local timelike logarithmic-phase expansion for $\psi$ is given in Section \ref{sec:asymptotic}.
\end{theorem}

\begin{remark}[Interpretation of the main results]\label{rem:scope}
Theorems \ref{thm:main}--\ref{thm:obstruction} distinguish differentiated physical energies, Lorentz-commuted spinor charges, and the undifferentiated low-frequency wave norm. The first are uniformly controlled; the second may have mild growth in our estimates; the third can grow at a sharp rate. Thus energy scattering in Theorem \ref{thm:scatter} is consistent with the obstruction in Theorem \ref{thm:obstruction}. The compact-support and regularity assumptions are deliberate: they permit an elementary physical-space proof, rather than a sharp regularity or noncompact-data theorem. The terms sharp and loss-free refer to the time powers in \eqref{eq:maindecay}, the absence of a light-cone ratio loss, the uniform bounds in \eqref{eq:physical}, and the attained growth order in \eqref{eq:L2limit}; they do not assert optimal regularity, a sharp boundary profile at the light cone, or uniform bounds for all Lorentz words. The comparison for general coupling matrices in Section \ref{sec:dichotomy} is a separate, conditional result.
\end{remark}

\subsection{Literature and the mass-dependent problem}\label{sec:comparison}
The long-time theory of Dirac--Klein--Gordon systems is sensitive to the two masses, the choice of coupling matrix, and the norm in which scattering is measured. We distinguish the Dirac mass $M$ and the boson mass $\mu$ in this discussion; our scalar problem has $(M,\mu)=(1,0)$. This is important when interpreting results for other mass configurations.

\subsubsection{Classical and low-regularity theories}
The early conformal approach of Choquet--Bruhat \cite{CB} addresses massless Maxwell--Dirac--Klein--Gordon models. Bachelot \cite{Bachelot} established a small-data theory for compatible massive Dirac--wave interactions, in particular the pseudoscalar Yukawa model.

The distinctive algebraic cancellations of Dirac bilinears have also played a central role in the low-regularity theory. D'Ancona--Foschi--Selberg \cite{DFS} identified a null structure in the Dirac equation via duality, complementing that in the boson equation. Wang \cite{WangCritical} obtained small-data global results at scaling-critical regularity with additional angular control in the massless and certain positive-mass regimes. Bejenaru--Herr \cite{BH} proved subcritical global well-posedness and scattering under $0<\mu<2M$; Candy--Herr \cite{CH} developed bilinear restriction estimates in variation spaces to treat resonant positive-mass configurations with angular regularity. Their Majorana-type large-data result \cite{CHMajorana} exploits a special polarization structure. These advances are complementary to the present high-regularity problem: these theories do not directly control the zero-boson-mass regime $M>0,\mu=0$, where the scalar potential produces a borderline time coefficient along timelike rays.

\subsubsection{Vector fields and mass-dependent decay}
In the physical-space theory, Li--Zang \cite{LZAsym,LZVF} developed decay and null decomposition estimates for massless spinors and nonlinear Dirac equations.

For the DKG system with a positive boson mass, Zhang \cite{Zhang} established small-data global existence, unified decay and top-order energy scattering uniformly for the Dirac mass in $[0,1]$ in three space dimensions; the scalar mass there is fixed to one. More recently, Cai--Dong--Li--Zhao \cite{CDLZ} treated a class of large data for the massless-spinor, massive-boson configuration. These results show the usefulness of distinguishing the wave-like and Klein--Gordon-like components, but they do not concern the same long-range mass configuration as \eqref{eq:model}.

\subsubsection{The uniform-energy question for scalar coupling}
The question motivating this work originates in the published paper of Dong--Li--Yuan \cite{DLY}. Their mass notation is $(m,M)=(0,1)$ (boson mass, Dirac mass), corresponding to our $(M,\mu)=(1,0)$. In the model classification of \cite{DLY}, Cases III and IV are the pseudoscalar and scalar couplings, respectively.

\topicheading{(a) The pseudoscalar uniform-energy theorem.}
The pseudoscalar theorem of \cite[Theorem 1.3]{DLY} assumes $N\ge13$ and weighted small initial data. It establishes
\[
 |\psi|\lesssim\varepsilon(t+r)^{-3/2},\qquad
 |\phi|\lesssim\varepsilon(t+r)^{-1}\langle t-r\rangle^{-1/2},
\]
as well as uniform control of $\|Z^I\psi\|_2+\|Z^I\phi\|_2+\|\partial Z^I\phi\|_2$ for $|I|\le N$, and linear scattering of the full solution in $H^{N-2}\times X^N$, where $X^N=(\dot H^{N+1}\cap\dot H^1)\times(\dot H^N\cap L^2)$. The hypotheses cover sufficiently small smooth compact data of the corresponding regularity.

\topicheading{(b) The scalar question and the different normal form.}
In \cite[Remarks 1.5--1.6]{DLY} the authors distinguish the zero-order wave norm from the standard wave energy, and leave the corresponding full uniform-energy question for Case IV open. In their discussion of the pseudoscalar nonlinear transformation in \cite{DLY} they identify the specific obstruction to transferring the pseudoscalar nonlinear transformation to scalar coupling: the latter lacks the $\gamma^5$ cancellation, leaving quadratic terms with weaker decay. This motivates retaining the scalar long-range coefficient in the first-order Dirac dynamics, rather than trying to remove it by that transformation.

The difference between these two wave norms is central: the standard free-wave energy is differentiated, whereas the inclusion of $\|\phi\|_2$ imposes an extra low-frequency requirement. Our Theorems \ref{thm:main} and \ref{thm:obstruction} separate the affirmative and negative parts of this problem. In fact, the term with the empty word $I=\varnothing$ in the scalar analogue of the full uniform-energy estimate of \cite{DLY} already fails for the compact Cauchy family of Theorem \ref{thm:obstruction}. This is a genuine low-frequency obstruction, not a limitation of the vector-field method. The positive part of our answer is the uniform differentiated wave energy and uniform Dirac translation energy; we do not assert a corresponding bound for every Lorentz-commuted spinor.

\subsubsection{The scalar long-range theory and the present energy problem}
The recent work of Borges \cite{Borges} studies the same massive-spinor, massless-boson scalar system through wave-packet analysis, with modified scattering and asymptotic completeness as central objectives. The question addressed here is distinct: which physical energies can remain uniformly bounded in the presence of the long-range interaction, and which bounds fail for solutions of the forward Cauchy problem? Our emphasis on this distinction is reflected in the following three aspects.

\topicheading{(a) Uniform energies and loss-free decay.}
The displayed estimates of \cite[Theorem 1.2]{Borges} (arXiv version 1) permit time growth $\langle t\rangle^{C\varepsilon}$ in the weighted vector-field norms, and the pointwise spinor bound contains the factor $(\langle t+r\rangle/\langle t-r\rangle)^{C\varepsilon}$. In Theorem \ref{thm:main}, under the smooth compact-data hypotheses \eqref{eq:data}, we instead obtain
\[
 |\psi(t,x)|\lesssim\varepsilon t^{-3/2},
 \qquad
 \sup_{t\ge2}\left(
 \sum_{|\alpha|\le N}\|\partial^\alpha\psi(t)\|_2
 +\sum_{|I|\le N}\|\partial Z^I\phi(t)\|_2\right)
 \lesssim\varepsilon .
\]
In particular the spinor decay has no ratio loss anywhere in the support, including near the light cone, and the physical energy estimate has no time-growth factor. Theorem \ref{thm:scatter} additionally gives a quantitative high-order differentiated wave scattering estimate (cf. \cite[Remark 6.16]{Borges} for the discussion of wave scattering in positive homogeneous Sobolev spaces, including standard energy). The displayed wave-packet estimates use a weighted hierarchy with $3|J|+|K|\le9$ and different low-frequency norms. Our estimates isolate the uniform ordinary translation and differentiated energies on smooth compact data; the comparison concerns the stated estimates, not a claim that such bounds cannot be derived by other methods or that the two data classes are ordered.

\topicheading{(b) A Cauchy-data obstruction with a computable leading coefficient.}
The modified asymptotics in \cite[Theorem 1.3]{Borges} and the backward construction in \cite[Theorem 1.11 and Proposition 7.1]{Borges} describe the same long-range mechanism and its possible nonzero profiles. Theorem \ref{thm:obstruction} establishes the obstruction directly from fixed, smooth, compactly supported initial spinors with identically zero initial wave, without prescribing final profiles or invoking a backward construction.

The class and purpose of our profile statement are more restricted: the work of Borges also addresses profile regularity and the inverse construction, whereas we use continuity on the open velocity ball, a local spinor phase, and a strong rescaled $L^2$ wave limit. With $y=v/\sqrt{1-|v|^2}$ and $u=(1-|v|^2)^{-1/2}$, the normalization is $w_\infty(v)=u\Phi_\infty(y)$, where $\Phi_\infty$ is the hyperboloidal wave coefficient. Thus a statement about the boundary behavior of $\Phi_\infty$ must not be identified with the same statement about $w_\infty$. Our forward construction gives the strong rescaled wave limit and the quantitative law \eqref{eq:L2limit}, together with the nonzero small-amplitude limit \eqref{eq:small-profile-limit}. Thus the leading coefficient of the $t^{1/2}$ growth is identified, to quadratic order in the data size, by an explicit retarded integral of the nonnegative density $(2\pi)^{-3}|\widehat\chi(y)|^2$ for the chosen polarized real-envelope Cauchy family. The obstruction occurs within precisely the same solution class for which the differentiated physical energy is uniformly controlled.

\topicheading{(c) A direct first-order physical-space mechanism.}
Rather than infer uniform energy bounds from a detailed nonlinear asymptotic expansion, we close the energy and sharp pointwise estimates first, using the exact spinorial current, an intrinsic hyperboloidal spin frame and a tangential first-order normal form. This same construction subsequently yields the local logarithmic phase, the timelike wave profile and the norm-growth law.

The scalar--pseudoscalar comparison in Section \ref{sec:dichotomy} further identifies the distinct low-frequency mechanisms through the massive spectral identities and an exact nonlinear axial current. The purpose is therefore not to repeat the modified-scattering or asymptotic-completeness theory, but to give an independent forward analysis of the energy question, including both its positive estimates and its sharp obstruction.

\subsubsection{Related wave--Klein--Gordon and asymptotic methods}
The hyperboloidal foliation estimates used here are related to LeFloch--Ma \cite{LM}, Dong--Wyatt \cite{DW}, and the conformal-energy refinements of Duan--Ma--Zhang \cite{DMZ}. The models in these references are not the first-order scalar Dirac--wave equation. Ionescu--Pausader \cite{IP} and Chen--Lindblad \cite{CL} obtained modified asymptotic behavior for coupled wave--Klein--Gordon systems; the latter also construct solutions with prescribed asymptotics. Those works illustrate how a wave potential of size $t^{-1}$ can modulate a massive field and produce an interior wave profile. For a related first-order setting with gauge coupling, see the modified-scattering theory for the massive Maxwell--Dirac system of Herr--Ifrim--Spitz \cite{HIS}; that system has a different coupling structure and is not the scalar model considered here.

Our proof uses a particularly simple algebraic feature of the Dirac system: the potential is a real scalar coefficient multiplying the normal mass matrix, while the tangential Dirac operator anticommutes with that matrix. The resulting correction is differential and first-order, unlike the quadratic oscillatory normal forms originating with Shatah \cite{Shatah} or the wave-packet amplitude extraction used in \cite{Borges} (see also the methodological account \cite{IT}). This distinction matters for both the weights and the organization of the energy estimates.

\subsubsection{The massive null structure}
The free-Dirac spacetime estimates of Li \cite{LiDivCurl} distinguish the two matrices $B_S=\beta$ and $B_P=i\beta\gamma^5$ in the massive same-energy-branch interaction: the pseudoscalar channel gains an additional low-frequency factor $K/M$. Both matrices possess the characteristic cancellation relative to $\alpha\cdot\omega$; this common property alone does not account for the different low-frequency behavior of the coupled wave.

Section \ref{sec:dichotomy} connects the massive spectral identity to the hyperboloidal rest frame and gives a direct axial-current argument for the zero-order wave norm. The gain in Li's theorem concerns localized free solutions on one spectral branch, not an unconditional gain in the time decay of every nonlinear pseudoscalar product. Our argument uses the exact nonlinear current identity, rather than assuming such a time-decay gain.

\subsection{The principal contributions and methodological advantages}\label{sec:contributions}
The principal issue is to retain the actual long-range interaction while establishing loss-free physical energy and decay estimates and identifying the precise obstruction to the undifferentiated wave bound. Four features distinguish the approach. The Lorentz spin representation, Clifford identities, and axial-current identity are standard algebraic ingredients; the methodological contribution lies in their combination with the weighted tangential correction, the coupled energy closure, and the forward construction of the wave obstruction.

\begin{enumerate}[label=\textup{(\roman*)},leftmargin=2em]
\item \textbf{A first-order normal form adapted to the geometric charge.}
On the hyperboloid $s^2=t^2-r^2$, the Dirac current yields the positive matrix $G=I-(x_a/t)\alpha^a$. We use the explicit spin frame $S$ of \eqref{eq:S} to conjugate the flux exactly to the intrinsic $L^2$ norm on $\mathbb H^3$. The rescaled spinor $A=s^{3/2}S\psi$ obeys
\[
 i\dsy A=(1-\phi)\beta A+s^{-1}\Tr A,\qquad
 \{\Tr,\beta\}=0.
\]
The correction $A^\sharp=A+(2s)^{-1}\beta\Tr A$ eliminates the borderline off-diagonal term, leaving a Hermitian diagonal potential, integrable geometric and differentiated-potential remainders at the required low orders, and a differentiated commuted source controlled within the same-order hierarchy. Thus the long-range coefficient is treated as phase, not as an error estimated by an absolute-value Gronwall bound. The exact commutator calculation, including the connection and differentiated potential, is recorded in Sections \ref{sec:frame}--\ref{sec:normal}. This construction does not require second-order factorization of the nonlinear equation, pseudodifferential spectral localization, or wave-packet testing in the global bootstrap.

\item \textbf{A same-order weighted hierarchy and high-order energy closure.}
The low-order pointwise norm is $\|uA\|_\infty$, $u=t/s$, rather than the weaker estimate obtained by losing a power at the light cone. The wave source is consequently of size $t^{-2}s^{-1}$ at zeroth order. We exploit this weight both in the retarded wave estimates and in the top-order current pairing with $\|(s/t)Z^I\phi\|_2$. A superadditive exponent hierarchy separates the lower-order interactions from the genuinely same-order feedback. The latter is controlled by coupling the Dirac charge to the conformal wave energy, not by assuming that the conformal energy is uniformly bounded. The small coefficient in the resulting normalized inequality is quadratic in the data size. After global continuation, the differentiated wave factors in translation commutations are integrable; this removes the remaining growth from translation charges and transfers the estimates to flat slices. The result is uniform physical energy, as distinct from a general uniform bound for Lorentz charges.

\item \textbf{A forward physical-space construction of the obstruction.}
The first-order phase-renormalized amplitude gives the nonlinear source before the limiting wave is constructed. Rescaling Kirchhoff's integral yields the profile and its strong rescaled $L^2$ limit; the elliptic relation then follows in distributions. For a fixed compact Cauchy family with zero initial wave, a second dominated-convergence argument yields the nonzero small-amplitude limit \eqref{eq:small-profile-limit}, whose coefficient is determined by the free Dirac evolution. In particular, the construction identifies initial data producing the obstruction, rather than selecting a nonzero final profile.

\item \textbf{A nonlinear low-frequency interpretation of the coupling dichotomy.}
The common characteristic null form is separated from the massive spectral cancellation, whose absence in the scalar channel permits a nonoscillatory source. The axial-current identity in Section \ref{sec:dichotomy} gives a closed estimate for the pseudoscalar wave contribution in $L^2\times\dot H^{-1}$ under quantitative decay bounds on the coupled solution. The estimate treats both spectral signs without frequency decompositions. It provides an independent low-frequency explanation of the pure pseudoscalar estimate and a conditional separation of the scalar and pseudoscalar contributions for mixtures. It does not presuppose a global theory for such mixtures.
\end{enumerate}
These features are complementary: the first two give a proof of forward stability, the third gives an obstruction within the same solution class, and the fourth concerns the structural origin of the obstruction. In particular, none of the proofs of the scalar main theorems uses the pseudoscalar comparison.

\subsection{Organization and logical dependencies}\label{sec:roadmap}
Sections \ref{sec:energies}--\ref{sec:normal} establish the exact current, spin frame, Sobolev estimates, and tangential correction. On a finite hyperboloidal interval, Section \ref{sec:pointwise} improves the low-order weighted norms using the rough bootstrap and a same-order retarded bound. Sections \ref{sec:nonlin}--\ref{sec:top} then couple the standard and conformal wave estimates to the actual Dirac charges. The normalized same-order inequality \eqref{eq:Mn} is absorbed with a coefficient $O_{N,\delta}(A^2\e^2)$. This is a simultaneous bootstrap, not an a priori assumption of uniform conformal energy.

\topicheading{Proof of Theorem \ref{thm:main}.}
The proof is completed in three explicitly identified parts: Section \ref{sec:bootstrap} fixes the constants, constructs the initial hyperboloidal data, and establishes global continuation and \eqref{eq:mainenergy} (Part I); Section \ref{sec:decay} proves the loss-free decay \eqref{eq:maindecay} (Part II); and Section \ref{sec:physical} establishes uniform translation charges and flat-slice fluxes, yielding \eqref{eq:physical} and completing the theorem (Part III).

\topicheading{Proof of Theorem \ref{thm:scatter}.}
The proof is given at the end of Section \ref{sec:physical}, immediately after Theorem \ref{thm:main} has been completed. It uses the sharp decay and uniform physical-energy estimates to prove integrability of the wave source and convergence of the free-wave Cauchy state.

\topicheading{Proof of Theorem \ref{thm:obstruction}.}
Section \ref{sec:asymptotic} contains the complete proof: construction of the phase-renormalized source, retarded wave profile, logarithmic phase, strong rescaled $L^2$ limit, and nonzero small-amplitude coefficient. It does not use the scattering theorem or assume an asymptotic phase in advance.

Section \ref{sec:dichotomy} is an independent, conditional comparison with the pseudoscalar channel. The appendices collect matrix and exponent computations.

\section{Hyperboloidal energies and exact spinorial null identities}\label{sec:energies}
We first record the energies and linear bounds used in the joint bootstrap. The algebraic estimate is needed in the top-order charge pairing; the wave estimates are the only input from the linear wave theory apart from the explicit retarded representation.
Define
\begin{equation}\label{eq:GeomG}
 v_a=\frac{x_a}{t},\qquad G=I_4-v_a\alpha^a,
 \qquad E_D(s,U)=\int_{\Hh_s}U^\dagger GU\,dx,
\end{equation}
where $dx$ denotes the Euclidean measure in the $x$-parametrization of $\Hh_s$. Write $\underline\partial_a=\partial_a+(x_a/t)\partial_t$ and
\begin{equation}\label{eq:KW}
 Kf=(s\dsx+2x^a\underline\partial_a)f,
\end{equation}
where $\dsx=(s/t)\partial_t$ is the $s$ derivative at fixed $x$. Thus $\underline\partial_a$ is the $x_a$ derivative at fixed $s$. We write $\|f\|_{2,s}=\|f\|_{L^2(\Hh_s,dx)}$; an unqualified $L^\infty$ norm of a field in an estimate at time $s$ is on that same slice. A different $s$ derivative at fixed $y=x/s$, denoted $\dsy$, will be used in Section \ref{sec:frame}. For a real wave $f$ set
\begin{align}
 E_W(s,f)&=\int_{\Hh_s}\left((s/t\,\partial_tf)^2+\sum_a(\underline\partial_af)^2\right)dx,\label{eq:EW}\\
 E_{\rm con}(s,f)&=\int_{\Hh_s}\left((Kf+2f)^2+\sum_a(s\underline\partial_af)^2\right)dx.\label{eq:EC}
\end{align}
The precise norms in Theorem \ref{thm:main} are
\begin{equation}\label{eq:DP}
\begin{aligned}
 \DD_p(s)&=\sum_{\abs I\le p}E_D(s,\widehat Z^I\psi)^{1/2},\\
 \WW_p(s)&=\sum_{\abs I\le p}E_W(s,Z^I\phi)^{1/2},\\
 \CC_p(s)&=\sum_{\abs I\le p}E_{\rm con}(s,Z^I\phi)^{1/2}.
\end{aligned}
\end{equation}
These are sums of square roots of energies, not sums of squared energies. One may equivalently use finite-dimensional $\ell^2$ sums; all constants then depend on $N$.

\begin{lemma}[Exact hyperboloidal spinorial algebra]\label{lem:geom}
The following matrix identities hold pointwise for $U,V\in\C^4$ on $\Hh_s$. For the integral estimates below, let $U,V$ also denote spinor fields of finite $E_D$ charge and let $f$ be bounded. Then
\begin{equation}\label{eq:keyG}
 G>0,\quad G^2\le2G,\quad \eta^2I_4\le2G,
 \quad G^{1/2}\beta G^{1/2}=\eta\beta,
\end{equation}
\begin{equation}\label{eq:bilinear}
 2U^\dagger\beta V=(GU)^\dagger\beta V+U^\dagger\beta(GV).
\end{equation}
Consequently,
\begin{equation}\label{eq:ellbilin}
 \norm{GU}_{L^2(\Hh_s)}+\norm{\eta U}_{L^2(\Hh_s)}\lesssim E_D(s,U)^{1/2},
\end{equation}
\begin{equation}\label{eq:trilinear}
 \int_E\eta |f|\,|2\operatorname{Im}(U^\dagger\beta V)|\,dx
 \le2\norm f_\infty E_D(s,U)^{1/2}E_D(s,V)^{1/2}
\end{equation}
for any measurable $E\subset\Hh_s$.
\end{lemma}
\begin{proof}
The spectral values of $\alpha\cdot v$ are $\pm\abs v$; the first three assertions follow from $\eta^2=1-\abs v^2$. Since $\beta(\alpha\cdot v)\beta=-\alpha\cdot v$, functional calculus gives
$G^{1/2}\beta G^{1/2}=\beta[(I+\alpha\cdot v)(I-\alpha\cdot v)]^{1/2}=\eta\beta$.
The anticommutator $\{G,\beta\}=2\beta$ proves \eqref{eq:bilinear}. Taking norms and using $\eta B(U,V)=2\operatorname{Im}[(G^{1/2}U)^\dagger\beta G^{1/2}V]$ with Cauchy--Schwarz on $E$ proves the remaining statements; here $B(U,V)=2\operatorname{Im}(U^\dagger\beta V)$.
\end{proof}

\begin{lemma}[Standard wave estimates and weighted Sobolev]\label{lem:waveLinear}
For smooth waves supported in $r\le t-1$ and vanishing to all orders at the lateral boundary (or by approximation by waves vanishing in a neighborhood of that boundary),
\begin{equation}\label{eq:we}
 E_W(s,f)^{1/2}\le E_W(2,f)^{1/2}+C\int_2^s\norm{\Box f}_{2,\tau}\,d\tau,
\end{equation}
\begin{equation}\label{eq:ce}
 E_{\rm con}(s,f)^{1/2}\le E_{\rm con}(2,f)^{1/2}+C\int_2^s\tau\norm{\Box f}_{2,\tau}\,d\tau.
\end{equation}
Moreover, with $\eta=s/t$,
\begin{equation}\label{eq:hardy}
 \norm{\eta f}_{2,s}\lesssim E_{\rm con}(s,f)^{1/2},
\qquad \abs{f(t,x)}\lesssim\frac1{s\sqrt t}\sum_{\abs J\le2}E_{\rm con}(s,L^J f)^{1/2}.
\end{equation}
\end{lemma}
\begin{proof}
Put $F=-\Box f$ and write $\nabla_s=\underline\nabla$ for the spatial gradient at fixed $s$. The flat wave-energy divergence identity is
\[
 \partial_t\tfrac12(|\partial_tf|^2+|\nabla_x f|^2)
 -\partial_{x_a}(\partial_tf\,\partial_{x_a}f)=F\partial_tf .
\]
The doubled flux across $t=\sqrt{s^2+r^2}$ is exactly $E_W$ in \eqref{eq:EW}; since $dt\,dx=\eta\,ds\,dx$, its derivative satisfies
$\tfrac12\frac{d}{ds}E_W(s,f)=\int_{\Hh_s}F\eta\partial_t f\,dx$.
For the conformal identity, in $(s,x)$ coordinates,
\[
 -\Box f=\dsx^2f+\frac3s\dsx f+\frac2s x\cdot\nabla_s\dsx f-\Delta_s f .
\]
With $M_f=Kf+2f$, one has $\dsx M_f=s(F+\Delta_s f)$ and $\nabla_s M_f=s\nabla_s\dsx f+2x\cdot\nabla_s(\nabla_s f)+4\nabla_s f$. Consequently, integration by parts in $dx$ gives
\begin{align*}
 \tfrac12\frac{d}{ds}E_{\rm con}(s,f)
 &=s\int M_f F\,dx+s\int M_f\Delta_s f\,dx\\
 &\quad+s\int|\nabla_s f|^2dx+s^2\int \nabla_s f\cdot\nabla_s\dsx f\,dx\\
 &=s\int M_f F\,dx.
\end{align*}
Here $\int x\cdot\nabla_s|\nabla_s f|^2dx=-3\int|\nabla_s f|^2dx$; all spatial boundary terms vanish by the support condition. Cauchy--Schwarz and the regularized square-root inequality (apply the differential inequality to $\sqrt{E+h}$ for $h>0$, integrate, and send $h\downarrow0$) yield \eqref{eq:we}--\eqref{eq:ce}, in agreement with \cite{DMZ,LM}. For the first assertion of \eqref{eq:hardy}, the three-dimensional Euclidean Hardy inequality for the restricted function $x\mapsto f(\sqrt{s^2+r^2},x)$ yields
$\norm{\eta f}_2\le\norm{(s/r)f}_2\le2s\norm{\underline\nabla f}_2$.
For the second assertion apply hyperboloidal Sobolev $\sup_{\Hh_s}t^{3/2}\abs h\lesssim\sum_{|J|\le2}\norm{L^Jh}_2$ to $h=\eta f$, use $L_a\eta=-v_a\eta$, and apply the first assertion to each commuted field. Thus $\abs f=\eta^{-1}\abs{\eta f}\lesssim (t/s)t^{-3/2}\sum E_{\rm con}^{1/2}$.
\end{proof}

\begin{lemma}[Retarded wave estimate]\label{lem:retarded}
Let $w$ solve $-\Box w=F$ with zero Cauchy data at $t=2$ and $F$ supported in $r\le t-1$. Suppose on the support wedge $\calK$ that
\begin{equation}\label{eq:Fass}
 |F(t,x)|\le A_Ft^{-2-\nu}(t-r)^{-1+\mu},
 \quad 0<\mu,\quad 0<\nu\le\tfrac12,
\end{equation}
then on $\calK$
\begin{equation}\label{eq:wret}
 |w(t,x)|\lesssim\frac{A_F}{\nu\mu}\,t^{-1}(t-r)^{\mu-\nu}.
\end{equation}
\end{lemma}
\begin{proof}
For completeness, use the positive Kirchhoff kernel and a radial majorant of $F$. For $r>0$, with $d=t-r\ge1$ and radial source variable $R$,
\begin{align*}
 |w(t,x)|&\le\frac{A_F}{2r}\int_2^t\int_{|r-(t-t')|}^{r+t-t'}
 R(t')^{-2-\nu}(t'-R)^{-1+\mu}\mathbf1_{R\le t'-1}\,dR\,dt'\\
 &\lesssim\frac{A_F}{r}\int_1^d q^{-1+\mu}\,dq\int_d^{t+r}p^{-1-\nu}\,dp .
\end{align*}
In the first line the integrand is understood as zero where $R>t'-1$. In the second line the integration domain has been enlarged only after replacing the integrand by a nonnegative majorant. Here $p=t'+R$, $q=t'-R$, the Jacobian equals $1/2$, and the support and backward-cone inequalities imply $1\le q\le d\le p\le t+r$. Also $R(t')^{-2-\nu}\lesssim p^{-1-\nu}$ since $R\le t'$. If $r\ge t/2$, the $p$ integral is at most $d^{-\nu}/\nu$ and $r^{-1}\le2/t$. If $0<r<t/2$, it is at most $2r d^{-1-\nu}$ and $d\ge t/2$. In both cases the $q$ integral is bounded by $d^\mu/\mu$. The bound at $r=0$ follows by continuity (or by the central Kirchhoff formula). Outside $\calK$ the retarded solution vanishes by finite propagation. This proves the positive-$\nu$ branch of \cite[Proposition 3.1]{DMZ}. Only $\mu=(1+a)/2$, $\nu=(1-a)/2$, $0\le a<1/4$, are used below, with a uniform constant. The same argument applies to bounded, measurable causal truncations of the source since the Kirchhoff kernel is positive; no derivatives fall on such cutoffs.
\end{proof}

\section{The global hyperboloidal spin frame and its Dirac operator}\label{sec:frame}
The purpose of this section is to obtain an intrinsic first-order equation and the pointwise weight that will control both the retarded source and the current. No nonlinear decay or uniform high-order energy is assumed here.
We introduce Cartesian coordinates on the future unit hyperboloid. Throughout the spin-frame and amplitude calculations, $\dsy$ denotes the $s$ derivative at fixed $y$; the wave energy uses instead $\dsx$. They are related by $\dsy=\dsx+s^{-1}x^a\underline\partial_a$. Lorentz boosts are tangent to the slices and satisfy $L_a=t\underline\partial_a=u\partial_{y_a}$ at fixed $s$.
\begin{equation}\label{eq:ycoord}
 y=x/s,\qquad u(y)=\sqrt{1+\abs y^2},\qquad t=su(y),\quad x=sy.
\end{equation}
The induced metric on $\mathbb H^3$ and its volume density are
\begin{equation}\label{eq:hmetric}
 h_{ab}=\delta_{ab}-\frac{y_ay_b}{u^2},\quad
 h^{ab}=\delta^{ab}+y_ay_b,\quad dV_h=\frac{dy}{u}.
\end{equation}
Put $\mathfrak a=y_a\alpha^a$ and define
\begin{equation}\label{eq:S}
 S(y)=\frac{(u+1)I-\mathfrak a}{\sqrt{2(u+1)}},\qquad
 S^{-1}(y)=\frac{(u+1)I+\mathfrak a}{\sqrt{2(u+1)}}.
\end{equation}
As $\mathfrak a^2=(u^2-1)I$, direct multiplication gives
\begin{equation}\label{eq:Sid}
 S^\dagger=S,\quad S\beta S=\beta,\quad
 S^2=uI-\mathfrak a=uG,
 \qquad S(u\gamma^0-y_a\gamma^a)S^{-1}=\beta.
\end{equation}
Set, for each commuted spinor $U_I=\widehat Z^I\psi$,
\begin{equation}\label{eq:AI}
 A_I(s,y)=s^{3/2}S(y)U_I(su,sy).
\end{equation}
Since $dx=s^3dy$ on $\Hh_s$, \eqref{eq:Sid} proves
\begin{equation}\label{eq:frameenergy}
 E_D(s,U_I)=\int_{\mathbb H^3}\abs{A_I}^2dV_h,
 \qquad
 t^{3/2}G^{1/2}U_I=uA_I.
\end{equation}
The latter identity motivates
\begin{equation}\label{eq:Pm}
 \PP_m(s)=\max_{\abs I\le m}\norm{uA_I(s)}_{L^\infty_y},\qquad 0\le m\le N.
\end{equation}
The refined bootstrap will be imposed only for $m\le3$; the higher-order norms in \eqref{eq:Pm} are used with the rough Sobolev estimate when $m+2\le N$. In the formulas below a scalar field on the hyperboloid is pulled back as $f(s,y)=f(su,sy)$.

\begin{proposition}[Explicit tangential operator]\label{prop:T}
Define
\begin{equation}\label{eq:Vcoeff}
 V^a(y)=\alpha^a+\frac{y_a}{u+1}\mathfrak a,
 \qquad \Gamma_a(y)=-\frac{[\mathfrak a,\alpha^a]}{4(u+1)}.
\end{equation}
Then the first-order tangential Dirac operator is
\begin{equation}\label{eq:Texplicit}
 \boxed{\ \Tr=-i\left(\sum_{a=1}^3V^a\partial_{y_a}+\frac{\mathfrak a}{u+1}\right)
 =-i\sum_aV^a(\partial_{y_a}+\Gamma_a).\ }
\end{equation}
It satisfies
\begin{equation}\label{eq:Tac}
 \{\Tr,\beta\}=0,
 \qquad \Tr\text{ is formally self-adjoint in }L^2(dV_h).
\end{equation}
The formal adjoint identity is on the domain $C_c^\infty(\mathbb H^3;\C^4)$.
In these variables the commuted Dirac equations are
\begin{equation}\label{eq:Aeq}
 i\dsy A_I=(1-\phi)\beta A_I+s^{-1}\Tr A_I+\mathcal F_I,
 \quad \mathcal F_I=-\sum_{\substack{J+L\sim I\\\abs J\ge1}}c_{IJL}(Z^J\phi)\beta A_L.
\end{equation}
\end{proposition}
\begin{proof}
At fixed $x$ or $t$, respectively,
\begin{equation*}
 \partial_t=u\dsy-\frac{u}{s}y_a\partial_{y_a},\qquad
 \partial_{x_a}=-y_a\dsy+\frac1s(\delta_{ab}+y_ay_b)\partial_{y_b}.
\end{equation*}
Write $h_0=u+1$, $\mathfrak a=y_a\alpha^a$, and let $C^a$ be the tangential coefficient before conjugating:
\[
 C^a=\gamma^a+y_a y_b\gamma^b-u y_a\gamma^0
     =\beta(\alpha^a-y_aS^2).
\]
The normal coefficient of $i\gamma^\mu\partial_\mu$ is $i\beta S^2$. Insert $U_I=s^{-3/2}S^{-1}A_I$ into the commuted equation and left-multiply by $s^{3/2}\beta S$. Since $S\beta S=\beta$, the coefficient of $i\dsy A_I$ becomes $I_4$, the mass term becomes $(1-\phi)\beta A_I$, and the transformed tangential coefficient is
\[
 \beta S C^a S^{-1}=S^{-1}\alpha^a S^{-1}-y_aI
 =\alpha^a+\frac{y_a}{h_0}\mathfrak a=V^a .
\]
The last equality follows from $\{\mathfrak a,\alpha^a\}=2y_a I$ and
$\mathfrak a\alpha^a\mathfrak a=2y_a\mathfrak a-|y|^2\alpha^a$. Direct differentiation of $S^{-1}$ also gives
\begin{align*}
 S\partial_{y_a}S^{-1}&=\tfrac12\alpha^a+\Gamma_a-\frac{y_a\mathfrak a}{2uh_0},\\
 \sum_a V^a\alpha^a&=(u+2)I,\qquad \sum_a y_a V^a=u\mathfrak a,\qquad
 \sum_a V^a\Gamma_a=\frac{\mathfrak a}{h_0}.
\end{align*}
Indeed $\sum_a\alpha^a[\mathfrak a,\alpha^a]=-4\mathfrak a$ (in dimension three) and $\sum_a y_a[\mathfrak a,\alpha^a]=0$, which yields the last identity. Combining these expressions yields
\[
 \sum_a V^a S\partial_{y_a}S^{-1}=\tfrac32I+\frac{\mathfrak a}{h_0}.
\]
The $-3/(2s)$ term from differentiating the factor $s^{-3/2}$ cancels its $3/(2s)$ counterpart above. Thus
\[
 i\dsy A_I+\frac{i}{s}\left(V^a\partial_{y_a}+\frac{\mathfrak a}{h_0}\right)A_I
  =(1-\phi)\beta A_I+\mathcal F_I .
\]
The commuted potential terms follow from Lemma \ref{lem:LieAlgebra} and the ordered scalar Leibniz rule. This proves \eqref{eq:Texplicit} and \eqref{eq:Aeq}.
For the intrinsic connection form, use the last connection identity above. Both $V^a$ and $\mathfrak a$ anticommute with $\beta$, whereas $[\beta,\Gamma_a]=0$, hence the first assertion in \eqref{eq:Tac}. For the second, the matrix-valued divergence identity
\begin{equation}\label{eq:divV}
 \sum_a\partial_{y_a}(u^{-1}V^a)=2u^{-1}\frac{\mathfrak a}{u+1}
\end{equation}
provides integration by parts and the formal self-adjointness of $-i(V^a\partial_{y_a}+\mathfrak a/(u+1))$.
\end{proof}

\begin{lemma}[Algebra of the modified commutators]\label{lem:LieAlgebra}
For the ten scalar Killing fields $Z$ and their spinorial partners $\widehat Z$ defined in \eqref{eq:boost},
\begin{equation}\label{eq:LieComm}
 [-i\gamma^\mu\partial_\mu+1,\widehat Z]=0,\qquad [\Box,Z]=0,
 \qquad Z(\overline{U}V)=\overline{\widehat ZU}V+\overline U\widehat ZV.
\end{equation}
The bilinear identity is valid for each generator (with $Z=\partial_\mu$ and $\widehat Z=\partial_\mu$ for translations). Also $\widehat Z(fU)=(Zf)U+f\widehat ZU$ for scalar $f$. Products satisfy the corresponding ordered Leibniz expansion, with at most the same total derivative order.
\end{lemma}
\begin{proof}
For the boosts, write $\widehat L_a=L_a-\alpha^a/2$. From $[\partial_t,L_a]=\partial_a$ and $[\partial_b,L_a]=\delta_{ab}\partial_t$,
$[-i\gamma^\mu\partial_\mu,L_a]=-i(\gamma^0\partial_a+\gamma^a\partial_t)$. Since $[\gamma^0,\alpha^a]=2\gamma^a$ and $[\gamma^b,\alpha^a]=2\delta_{ab}\gamma^0$, the constant matrix correction cancels this commutator. For rotations, $[\partial_c,\Omega_{ab}]=\delta_{ca}\partial_b-\delta_{cb}\partial_a$ and for $a\ne b$,
$[\gamma^a,\gamma^a\gamma^b]=-2\gamma^b$, $[\gamma^b,\gamma^a\gamma^b]=2\gamma^a$, with the other gamma matrices commuting with $\gamma^a\gamma^b$. These identities give cancellation with $-\gamma^a\gamma^b/2$; translations are immediate. The mass commutes with every generator. The scalar commutator $[\Box,Z]$ vanishes since translations, boosts and rotations are Minkowski Killing fields; it also follows directly from the same scalar derivative commutators. For the scalar bilinear, the correction matrices $C_Z=\widehat Z-Z$ satisfy $C_Z^\dagger\beta+\beta C_Z=0$: boosts use $\{\beta,\alpha^a\}=0$, and spatial rotations use $[\beta,\gamma^a\gamma^b]=0$ and $(\gamma^a\gamma^b)^\dagger=-\gamma^a\gamma^b$. Expanding the ordinary Leibniz rule gives \eqref{eq:LieComm}. Iteration produces the asserted ordered expansions with finite combinatorial coefficients.
\end{proof}

\begin{lemma}[Weighted spinorial Sobolev]\label{lem:spinSob}
Let $k,m$ be nonnegative integers with $m+k+2\le N$. Then
\begin{equation}\label{eq:spinsob}
 \max_{\abs I\le m}\norm{u\Tr^{\,k} A_I}_{L^\infty_y}
 \le C_{m,k}\DD_{m+k+2}(s).
\end{equation}
In particular, $\PP_m(s)\lesssim\DD_{m+2}(s)$.
\end{lemma}
\begin{proof}
We give the complete weight and commutator bookkeeping.  First, for an arbitrary smooth scalar- or vector-valued function $f$ restricted to $\Hh_s$, the standard Euclidean $H^2$ Sobolev embedding on a ball of radius comparable with $t_0=(s^2+|x_0|^2)^{1/2}$ gives
\begin{equation}\label{eq:scaleSob}
 t_0^{3/2}|f(x_0)|\le C\sum_{|J|\le2}\|L^J f\|_{L^2(\Hh_s)}.
\end{equation}
For completeness, choose $B=B(x_0,t_0/8)$ in the Euclidean $x$-parametrization of the hyperboloid. On $B$, $7t_0/8\le t(x)\le9t_0/8$. Rescaling the ordinary Sobolev inequality gives
$|f(x_0)|\le Ct_0^{-3/2}\sum_{k\le2}t_0^k\|\nabla_x^k f\|_{L^2(B)}$.
The derivatives along $\Hh_s$ are $\partial_{x_a}|_{s}=t^{-1}L_a$, and differentiating once more produces only bounded coefficient combinations of $L_aL_b f$, $L_af$ and $f$ on $B$. This proves \eqref{eq:scaleSob} with a constant independent of $s,x_0$.

Set $v=y/u=x/t$, $\eta=1/u$. Then
\begin{equation}\label{eq:vetaBoost}
 L_a v_b=\delta_{ab}-v_av_b,\qquad L_a\eta=-v_a\eta.
\end{equation}
The connection coefficients are smooth bounded rational functions of $(v,\eta)$:
\begin{equation}\label{eq:compactCoeffs}
 \Gamma_a=-\frac{[v_b\alpha^b,\alpha^a]}{4(1+\eta)},\quad
 \frac{V^a}{u}=\eta\alpha^a+\frac{v_a(v_b\alpha^b)}{1+\eta},\quad
 \frac{\mathfrak a}{u+1}=\frac{v_b\alpha^b}{1+\eta}.
\end{equation}
Here $|v|\le1$, $0<\eta\le1$, so all coefficients in \eqref{eq:compactCoeffs} and every fixed finite word of boosts applied to them are uniformly bounded by \eqref{eq:vetaBoost}. This proves the required uniformity even as $r/t\to1$.

Directly differentiating $S$ gives the \emph{exact} gauge-boost identity
\begin{equation}\label{eq:gaugeBoostProof}
 L_a A_I=s^{3/2}S\widehat L_aU_I+\Gamma_a A_I.
\end{equation}
As $Q=G^{1/2}=u^{-1/2}S$, this becomes
\begin{equation}\label{eq:QCommProof}
 L_a(QU_I)=Q\widehat L_aU_I+(\Gamma_a-\tfrac12v_a I_4)QU_I.
\end{equation}
The matrix in parentheses and all of its boosted derivatives are bounded by \eqref{eq:compactCoeffs}. Inductively, each $L^{\le2}(QU_I)$ is a finite sum of bounded matrix coefficients multiplied by $Q\widehat Z^J\psi$ with $|J|\le |I|+2$. Since $Q^2=G$, we have $\|Q\widehat Z^J\psi\|_{L^2(\Hh_s)}=E_D(s,\widehat Z^J\psi)^{1/2}$. Applying \eqref{eq:scaleSob} to $QU_I$ gives
\begin{equation}\label{eq:QSharp}
 \sup_{\Hh_s}t^{3/2}|QU_I|\le C\DD_{|I|+2}(s).
\end{equation}

Next write $\Tr =-i(V^a/u)L_a-i\mathfrak a/(u+1)$. Its coefficients and their boosted derivatives are bounded by \eqref{eq:compactCoeffs}; using \eqref{eq:gaugeBoostProof} inductively, $\Tr ^kA_I$ becomes a finite sum of $M_J(y)s^{3/2}S\widehat Z^J\psi$, $|J|\le |I|+k$, where every $M_J$ and its boosted derivatives are uniformly bounded. Hence
\[
 u|\Tr ^kA_I|\lesssim \sum_{|J|\le|I|+k}us^{3/2}|S\widehat Z^J\psi|
 =\sum_{|J|\le|I|+k}t^{3/2}|Q\widehat Z^J\psi|.
\]
Since $u\ge1$, \eqref{eq:QSharp} proves \eqref{eq:spinsob}. The estimate is uniform up to the cone.
\end{proof}

\begin{lemma}[Pointwise spinorial scalar source]\label{lem:waveSrc}
For every pair of commuted spinors $U_I,U_J$,
\begin{equation}\label{eq:sourcepoint}
 \overline{U_I}U_J=s^{-3}A_I^\dagger\beta A_J,
 \qquad \abs{\overline{U_I}U_J}\le \eta^2 s^{-3}\PP_{\abs I}(s)\PP_{\abs J}(s)
\end{equation}
whenever the indices are in the indicated range. Moreover,
\begin{equation}\label{eq:sourceL2}
 \norm{\overline{U_I}U_J}_{2,s}
 \lesssim s^{-3/2}\PP_{\abs I}(s)E_D(s,U_J)^{1/2}
\end{equation}
if $U_I$ is the lower-order factor, and symmetrically with $I,J$ exchanged.
\end{lemma}
\begin{proof}
The first identity is $S^{-1}\beta S^{-1}=\beta$ from \eqref{eq:Sid}. Since $|A_I|\le u^{-1}\PP_{|I|}$, the pointwise assertion follows. For the $L^2$ assertion use $dx=s^3dy$ and $dV_h=dy/u$:
\[
 \|\overline{U_I}U_J\|_{2,s}\le s^{-3/2}\PP_{|I|}\|u^{-1}A_J\|_{L^2(dy)}
 \le s^{-3/2}\PP_{|I|} E_D(s,U_J)^{1/2}.
\]
The same estimate is valid with the higher-order norms already defined in \eqref{eq:Pm}; to use Lemma \ref{lem:spinSob} for the lower factor one requires its order plus two to be at most $N$.
\end{proof}

\section{A first-order tangential normal form and its full remainder}\label{sec:normal}
The exact identity below is the key step in the low-order pointwise argument and later in the asymptotic analysis. We use the rough energy bootstrap only to estimate the error terms; the high-order energy estimates themselves will be closed in Sections \ref{sec:nonlin}--\ref{sec:bootstrap}.
Set
\begin{equation}\label{eq:HKn}
 H=(1-\phi)\beta,\qquad \mathscr K=\tfrac12\beta \Tr ,
 \qquad A_I^\sharp=A_I+s^{-1}\mathscr K A_I.
\end{equation}
Since $\phi$ is real, $H=H^\dagger$. Also $[\mathscr K,\beta]=-\Tr $ and
\begin{equation}\label{eq:Kcomm}
 [\phi\beta,\mathscr K]=\phi \Tr +\tfrac12[\Tr ,\phi],
 \quad [\Tr ,f]=-iV^a\partial_{y_a}f.
\end{equation}
Since $\mathscr K$ is independent of $s$ at fixed $y$, applying $i\dsy-H$ to $A_I+s^{-1}\mathscr K A_I$ gives
\begin{align*}
 (i\dsy-H)A_I^\sharp={}&s^{-1}\Tr A_I+\mathcal F_I-is^{-2}\mathscr K A_I
 +s^{-1}[\mathscr K,H]A_I\\
 &+s^{-2}\mathscr K\Tr A_I+s^{-1}\mathscr K\mathcal F_I .
\end{align*}
The commutator $[\mathscr K,H]=-\Tr+[\phi\beta,\mathscr K]$ cancels the first term; no $s$ derivative of the potential is introduced. Hence the exact identity is
\begin{equation}\label{eq:sharp}
 (i\dsy-H)A_I^\sharp=
 s^{-2}(\mathscr K\Tr -i\mathscr K)A_I
 +s^{-1}[\phi\beta,\mathscr K]A_I
 +(I+s^{-1}\mathscr K)\mathcal F_I.
\end{equation}
Thus there are precisely seven families of terms:
\begin{align}
 R_I^{(1)}&=\tfrac1{2s^2}\beta \Tr ^2A_I,&
 R_I^{(2)}&=-\tfrac{i}{2s^2}\beta \Tr A_I,\notag\\
 R_I^{(3)}&=s^{-1}\phi \Tr A_I,&
 R_I^{(4)}&=\tfrac1{2s}[\Tr ,\phi]A_I,\label{eq:seven}\\
 R_I^{(5)}&=-\sum_{J,L}c_{IJL}(Z^J\phi)\beta A_L,&
 R_I^{(6)}&=\tfrac1{2s}\sum_{J,L}c_{IJL}(Z^J\phi)\Tr A_L,\notag\\
 R_I^{(7)}&=\tfrac1{2s}\sum_{J,L}c_{IJL}[\Tr ,Z^J\phi]A_L.&&\notag
\end{align}
Here all sums are over $J+L\sim I$, $\abs J\ge1$, hence $\abs L<\abs I$. The last two terms come from
$\mathscr K(-f\beta A_L)=\tfrac12f\Tr A_L+\tfrac12[\Tr,f]A_L$.
No spin-connection or product-rule terms have been discarded, and no inverse of $I+s^{-1}\mathscr K$ is needed in the subsequent estimates.

\begin{lemma}[Integrability of the regularized remainder]\label{lem:remainder}
Suppose on $[2,S]$ the energy bounds
\begin{equation}\label{eq:bootpre}
 \DD_p(s)\le B_D\e s^{a_p},\quad
 \CC_p(s)\le B_C(\e+\e^2s^{1/2+a_p}),\quad 0\le p\le N
\end{equation}
hold, where $a_N<1/4$ and $0<\e\le1$. For $0\le m\le3$, each $\abs I\le m$ satisfies
\begin{equation}\label{eq:Rint}
 \sum_{q\in\{1,2,3,4,6,7\}}\int_2^S\norm{uR_I^{(q)}}_\infty\,ds
 \le C_NB_D\e+C_NB_DB_C(\e^2+\e^3).
\end{equation}
Furthermore $\norm{u(A_I^\sharp-A_I)}_\infty\lesssim B_D\e$ uniformly in $s\in[2,S]$.
\end{lemma}
\begin{proof}
Define $\Phi_j(s)=\max_{|J|\le j}\|Z^J\phi\|_\infty$ for $0\le j\le N$ and $\Theta_j(s)=\max_{|J|\le j}\|[\Tr,Z^J\phi]\|_\infty$ for $0\le j\le N-1$. The rough conformal Sobolev estimate \eqref{eq:hardy} gives the first estimate below for $j+2\le N$ and the second for $j+3\le N$:
\begin{align}
 \Phi_j(s)&
 \lesssim B_C\e s^{-3/2}+B_C\e^2s^{-1+a_{j+2}},\label{eq:PhiR}\\
 \Theta_j(s)&
 \lesssim B_C\e s^{-3/2}+B_C\e^2s^{-1+a_{j+3}}.\label{eq:ThetaR}
\end{align}
For the latter we used $[\Tr ,f]=-i(V^a/u)L_af$ and boundedness of $V^a/u$. From Lemma \ref{lem:spinSob},
\begin{equation}\label{eq:Qmk}
 Q_{m,k}(s):=\max_{\abs I\le m}\norm{u\Tr^kA_I}_\infty
 \lesssim B_D\e s^{a_{m+k+2}}.
\end{equation}
The following table displays the actual time powers for the integrands; all constants also contain the factors shown in the last column.
\begin{center}\small
\renewcommand{\arraystretch}{1.2}
\begin{tabularx}{\linewidth}{@{}>{$}c<{$} >{\raggedright\arraybackslash}X l@{}}
\toprule
\multicolumn{1}{c}{Term}&\multicolumn{1}{c}{Dominating time powers}&\multicolumn{1}{c}{Size}\\\midrule
R^{(1)}&$s^{-2+a_{m+4}}$&$B_D\e$\\
R^{(2)}&$s^{-2+a_{m+3}}$&$B_D\e$\\
R^{(3)}&$s^{-5/2+a_{m+3}}$; $s^{-2+a_2+a_{m+3}}$&$B_DB_C(\e^2+\e^3)$\\
R^{(4)}&$s^{-5/2+a_{m+2}}$; $s^{-2+a_3+a_{m+2}}$&$B_DB_C(\e^2+\e^3)$\\
R^{(6)}&$s^{-5/2+a_{k+3}}$; $s^{-2+a_{j+2}+a_{k+3}}$&$B_DB_C(\e^2+\e^3)$\\
R^{(7)}&$s^{-5/2+a_{k+2}}$; $s^{-2+a_{j+3}+a_{k+2}}$&$B_DB_C(\e^2+\e^3)$\\
\bottomrule
\end{tabularx}
\end{center}
Here $1\le j\le m\le3$ and $k\le m-j$ in the last two rows. Every power is strictly less than $-3/2$ because $a_N<1/4$, $a_{j+2}+a_{k+3}\le2a_N<1/2$, and likewise for the other pairs. Moreover $m+4\le7\le N$, $j+3\le6\le N$, so none of the estimates exceeds the available regularity. Finally
$\norm{u(A_I^\sharp-A_I)}_\infty\lesssim s^{-1}Q_{m,1}(s)\lesssim B_D\e s^{-1+a_{m+3}}\lesssim B_D\e$.
\end{proof}

\begin{corollary}[A unitary inequality with only one nonintegrable source]\label{cor:unitary}
Under \eqref{eq:bootpre}, for $m\le3$ and all $s\in[2,S]$,
\begin{equation}\label{eq:Pbasic}
 \PP_m(s)\le C_NB_D\e+C_NB_DB_C(\e^2+\e^3)
 +C_N\sum_{\substack{j+k\le m\\j\ge1}}\int_2^s\Phi_j(\tau)\PP_k(\tau)\,d\tau.
\end{equation}
\end{corollary}
\begin{proof}
At fixed $y$, $H(s,y)$ is Hermitian; consequently the propagator of $i\dsy-H$ has operator norm one. Apply Duhamel to \eqref{eq:sharp} and take the $u$ weighted supremum. The terms other than $R^{(5)}$ are controlled by Lemma \ref{lem:remainder}. The initial weighted regularized amplitude is $O_N(B_D\e)$ by Lemma \ref{lem:spinSob} with $k=0,1$ and the rough bound at $s=2$. The $R^{(5)}$ terms are bounded by the final integral in \eqref{eq:Pbasic}.
\end{proof}

\section{The low-order refined pointwise hierarchy}\label{sec:pointwise}
All estimates in this and the next two sections concern a finite hyperboloidal interval $[2,S]$, prior to global continuation. We assume the local solution on $[2,5/2]$ and its restriction to $\Hh_2$ constructed in the independent local Lemma \ref{lem:bridge}, together with its local hyperboloidal continuation on $[2,S]$. The low-order bounds are improved under the joint bootstrap, not its conclusion. To justify use of retarded wave estimates on this finite domain, define
\[
 \mathcal K_{\le S}=\{(t,x)\in\calK:s(t,x)\le S\}.
\]
For any observation point in $\mathcal K_{\le S}$, every point in its causal past with $t'\ge2$ and in $\calK$ also has $s'\le S$: along a future-directed causal curve inside the cone, $ds/d\lambda=(t\dot t-x\cdot\dot x)/s\ge0$. The points of this past with $s'<2$ satisfy $t'<5/2$ by \eqref{eq:cone} and are supplied by the initial local solution. Points outside $\calK$ have zero field by finite propagation. Thus the already constructed source, extended by zero outside $\mathcal K_{\le S}$, gives the retarded solution on the finite observation domain by the domain-of-dependence identity for the wave equation. The same is true for a commuted wave: its homogeneous Cauchy data at $t=2$ are $(Z^I\phi,\partial_t Z^I\phi)|_{t=2}$, computed from the full nonlinear initial jets, not from commuting the original homogeneous wave. The jets are controlled in Lemma \ref{lem:bridge}. No global flat-time solution is being assumed.
The main point is to recover the growth exponent $a_m$, not the derivative-losing $a_{m+2}$ from the rough Sobolev estimate. We use Lemma \ref{lem:retarded} on the wave equation after commuting with $Z$.

\begin{lemma}[Same-order wave pointwise bound]\label{lem:wavePoint}
Suppose $1\le m\le3$ and work in the finite-interval local setting described above, including the local solution of Lemma \ref{lem:bridge} with data \eqref{eq:data}. More explicitly, the actual commuted Cauchy jets $(f_{0,I},f_{1,I})=(Z^I\phi,\partial_tZ^I\phi)|_{t=2}$ for $|I|\le m$ are supported in the unit ball and satisfy $\|f_{0,I}\|_{C^1}+\|f_{1,I}\|_\infty\le C_0\e$, and the early commuted source on $2\le t\le5/2$ is bounded by $C_0\e^2$, where $C_0=C_0(N)$. Assume the bootstrap \eqref{eq:bootpre} holds on $[2,S]$ and $\PP_k(s)\le A\e s^{a_k}$ for $0\le k<m$, with $A\ge1$. Define
\begin{equation}\label{eq:Xm}
 X_m(s)=\sup_{2\le\tau\le s}\tau^{-a_m}\PP_m(\tau).
\end{equation}
Then on $\Hh_\tau$ for $2\le\tau\le s$,
\begin{equation}\label{eq:wavePoint}
 \Phi_m(\tau)\le C_N\e\,\tau^{-1}
 +C_N\big(A\e X_m(s)+A^2\e^2\big)\tau^{-1+a_m}.
\end{equation}
For each already established lower order $1\le j<m$, the same estimate holds with $m$ replaced by $j$ and $X_j$ replaced by $A\e$.
\end{lemma}
\begin{proof}
By the compatibility of modified Lorentz differentiation with the scalar Dirac bilinear form,
\begin{equation}\label{eq:sourcecomm}
 Z^I(\bar\psi\psi)=\sum_{J+L\sim I} c_{IJL}\overline{U_J}U_L.
\end{equation}
Fix the upper hyperboloidal endpoint $s_*\le S$ and an observation point $(t,x)$ with $2\le s(t,x)\le s_*$. For source points $(t',z)$ in its causal past within the wedge, put $\sigma=\sqrt{(t')^2-|z|^2}$. Outside the part with $\sigma<2$ one has $2\le\sigma\le s(t,x)\le s_*$ by the preceding domain-of-dependence observation. For $|I|\le m$, Lemma \ref{lem:waveSrc} bounds the top-order interactions by $C_N\eta^2(t',z)\sigma^{-3}A\e X_m(s_*)\sigma^{a_m}$ and the remaining interactions by $C_N\eta^2(t',z)\sigma^{-3}A^2\e^2\sigma^{a_m}$, because $a_j+a_k\le a_{j+k}\le a_m$. Hence
\begin{equation}\label{eq:sourcedecay}
 \begin{aligned}
 |Z^I(\bar\psi\psi)(t',z)|
 &\le C_N(A\e X_m(s_*)+A^2\e^2)\frac{\sigma^2}{(t')^2}\sigma^{-3+a_m}\\
 &\le C_N(A\e X_m(s_*)+A^2\e^2)\,
 (t')^{-5/2+a_m/2}(t'-|z|)^{-1/2+a_m/2}.
 \end{aligned}
\end{equation} The earlier region $\sigma<2$ is covered by Lemma \ref{lem:bridge}; its already commuted source contributes $O_N(\e^2)t^{-1}$. The homogeneous wave with the full commuted initial jets satisfies $O_N(\e)t^{-1}$. Indeed, for $T=t-2$ and the spherical mean $\mathcal M_T$, Kirchhoff's homogeneous formula is
\[
 w_{\rm hom}(t,x)=\partial_T(T\mathcal M_T f_0)(x)+T\mathcal M_T f_1(x).
\]
If $f_0,f_1$ are supported in the unit ball, for $T\ge2$ the intersection with the sphere of radius $T$ has surface area bounded by an absolute constant, hence angular area $O(T^{-2})$. Expanding the derivative into a mean of $f_0$ and $T$ times a mean of $\omega\cdot\nabla f_0$ gives $|w_{\rm hom}|\lesssim (1+t)^{-1}(\|f_0\|_{C^1}+\|f_1\|_\infty)$. Bounded $T$ is immediate from the same formula. The required norms of these actual commuted Cauchy data are $O_N(\e)$ by Lemma \ref{lem:bridge}.
Apply Lemma \ref{lem:retarded} with $\mu=(1+a_m)/2$ and $\nu=(1-a_m)/2$. Then
\[
 |Z^I\phi(t,x)|\le C_N\e t^{-1}
 +C_N(A\e X_m(s_*)+A^2\e^2)t^{-1}(t-r)^{a_m}.
\]
Since $t-r\le s(t,x)\le t$, taking the supremum on each observation slice gives \eqref{eq:wavePoint}, with no factor $a_m^{-2}$.
\end{proof}

\begin{proposition}[The four refined levels]\label{prop:Pclosure}
Under \eqref{eq:bootpre}, fix $A\ge4c_{\rm pt}B_D$, with $c_{\rm pt}$ depending only on $N$. Assume the finite-interval local setting above and $0<\e,\delta\le1$. For $\e$ sufficiently small depending on $N,\delta,A,B_D,B_C$ (in particular as in \eqref{eq:epsP}), the successive estimates
\begin{equation}\label{eq:Ptarget}
 \boxed{\ \PP_0(s)\le\tfrac12A\e,\quad
 \PP_1(s)\le\tfrac12A\e s^{\delta},\quad
 \PP_2(s)\le\tfrac12A\e s^{4\delta},\quad
 \PP_3(s)\le\tfrac12A\e s^{9\delta}\ }
\end{equation}
hold on $[2,S]$, provided the preliminary pointwise bootstrap $\PP_m(s)\le A\e s^{a_m}$ is assumed for $0\le m\le3$.
\end{proposition}
\begin{proof}
For $m=0$ the sum in \eqref{eq:Pbasic} is empty. Thus
$\PP_0(s)\le c_{\rm pt}B_D\e+C_NB_DB_C(\e^2+\e^3)$, which is improved by the choice of $A$ and small $\e$.
Assume $1\le m\le3$ and the assertion holds at smaller indices. Separate the $j=m,k=0$ summand in \eqref{eq:Pbasic}. From Lemma \ref{lem:wavePoint},
\begin{align}
 \int_2^s\Phi_m(\tau)\PP_0(\tau)\,d\tau
 &\lesssim C_NA\e^2\log s\notag\\
 &\quad+C_NA\e(A\e X_m(s)+A^2\e^2)
 \int_2^s\tau^{-1+a_m}\,d\tau\notag\\
 &\lesssim s^{a_m}\left(\frac{C_NA\e^2}{a_m}
 +\frac{C_NA^2\e^2X_m(s)}{a_m}
 +\frac{C_NA^3\e^3}{a_m}\right).
\label{eq:topP}
\end{align}
For the other pairs $1\le j<m$, $0\le k\le m-j$, using the already improved lower orders and their same-order wave bounds yields
\begin{equation}\label{eq:crossP}
 \int_2^s\Phi_j(\tau)\PP_k(\tau)\,d\tau
 \lesssim C_Ns^{a_m}
 \left(\frac{A\e^2}{\delta}+\frac{A^3\e^3}{\delta}\right).
\end{equation}
Indeed $a_j+a_k\le a_m$ and $a_j\ge\delta$; if $k=0$, a logarithm is estimated by $\log s\lesssim s^{a_m}/a_m$.
For a fixed $s\in[2,S]$, apply \eqref{eq:Pbasic}, \eqref{eq:topP}, and \eqref{eq:crossP} first with an arbitrary endpoint $\sigma\in[2,s]$. Use $X_m(\sigma)\le X_m(s)$, divide by $\sigma^{a_m}$, and only then take the supremum over $\sigma$. The supremum is finite by the preliminary pointwise bootstrap. We obtain, with
$\Lambda_{\rm pt}=1+A+B_D+B_C$ and $0<\e,\delta\le1$,
\begin{equation}\label{eq:mainPclosure}
 \boxed{\ X_m(s)\le c_{\rm pt}B_D\e
 +\frac{C_N\Lambda_{\rm pt}^3\e^2}{\delta}
 +\frac{C_NA^2\e^2}{\delta}X_m(s),\qquad m=1,2,3.\ }
\end{equation}
For the latter to close it suffices that
\begin{equation}\label{eq:epsP}
 C_NA^2\e^2\delta^{-1}\le\tfrac14,\qquad
 C_N\Lambda_{\rm pt}^3\e\delta^{-1}\le\tfrac1{16}A,
\end{equation}
which are compatible with the stated $A\ge4c_{\rm pt}B_D$. Indeed absorption gives $X_m\le(4/3)(A/4+A/16)\e=5A\e/12<A\e/2$. The zeroth-level estimate similarly improves for these choices. This completes the induction.
\end{proof}

\section{Uniform estimates of the wave source at every order}\label{sec:nonlin}
This is the quantitative bridge between the pointwise hierarchy and the high-order energies. We use the shorthand $\PP_j\lesssim A\e s^{a_j}$ only when $j\le3$; for higher low factors we use $\PP_j\lesssim\DD_{j+2}$ from Lemma \ref{lem:spinSob}.

\begin{proposition}[Wave source in $L^2$]\label{prop:waveL2}
Suppose
\begin{equation}\label{eq:bootALLpre}
 \DD_p(s)\le B_D\e s^{a_p},\qquad
 \PP_m(s)\le A\e s^{a_m}\ (m\le3).
\end{equation}
For $0\le p\le N$,
\begin{equation}\label{eq:Fp}
 \norm{Z^{\le p}(\bar\psi\psi)}_{2,s}
 \le C_NA\e s^{-3/2}\DD_p(s)
 +C_N\Xi\e^2s^{-3/2+a_p-2\delta}\mathbf1_{p\ge2},
\end{equation}
where $\Xi=B_D(A+B_D)$ and $Z^{\le p}$ denotes the finite family of words of length at most $p$.
\end{proposition}
\begin{proof}
Write each bilinear term as $\overline{U_j}U_k$ with $j+k\le p$, and set $j\le k$. If $j=0$, \eqref{eq:sourceL2} gives $C_NA\e s^{-3/2}\DD_p$. If $1\le j\le3$, it gives $C_N A B_D\e^2s^{-3/2+a_j+a_k}$ and
\begin{equation}\label{eq:convex0}
 a_p-a_j-a_k\ge2jk\delta\ge2\delta
\end{equation}
whenever $j+k=p$ (lower-order totals have only smaller powers). If $j\ge4$, use $\PP_j\lesssim\DD_{j+2}$ to obtain $C_NB_D^2\e^2s^{-3/2+a_{j+2}+a_k}$. As $j\le k$ and $j\ge4$,
\begin{equation}\label{eq:convex1}
 \frac{a_p-a_{j+2}-a_k}{\delta}\ge2j(k-2)-4\ge12.
\end{equation}
All indices $j+2$ lie below $N$. Summing proves \eqref{eq:Fp}; there are no genuinely mixed ($j,k\ge1$) terms at $p\le1$.
\end{proof}

\begin{corollary}[Wave energies]\label{cor:waveEN}
Under the hypotheses of Proposition \ref{prop:waveL2}, assume also that the solution is in the finite-interval setting above and that $\WW_p(2)+\CC_p(2)\le C_0\e$ for every $0\le p\le N$, as supplied by Lemma \ref{lem:bridge}. Here $C_0=C_0(N)$ may be enlarged to dominate both initial-energy constants. Then, for each $0\le p\le N$,
\begin{align}
 \WW_p(s)&\le C_0\e+C_N\e^2(AB_D+\Xi),\label{eq:Wresult}\\
 \CC_p(s)&\le C_0\e+C_NA\e\int_2^s\tau^{-1/2}\DD_p(\tau)\,d\tau
 +C_N\Xi\e^2s^{1/2+a_p-2\delta}\mathbf1_{p\ge2}.
\label{eq:Cresult}
\end{align}
\end{corollary}
\begin{proof}
Insert \eqref{eq:Fp} into \eqref{eq:we}, \eqref{eq:ce}. The standard energy is integrable because $-3/2+a_N<-5/4$, while the conformal-energy source contains $\tau^{-1/2}\DD_p$ and a remainder $\tau^{-1/2+a_p-2\delta}$. This yields \eqref{eq:Wresult}--\eqref{eq:Cresult}, including the initial values supplied by \eqref{eq:data} and the finite slab.
\end{proof}

\section{The top-order charge and conformal-energy coupling}\label{sec:top}
The standard wave bound is already a consequence of the source estimate in Section \ref{sec:nonlin}. It remains to close the nonintegrable conformal feedback, retaining the individual current square root before summation. This is the only top-order step that must be absorbed rather than directly integrated.
The scalar coupling is essential here: the same-word term, given by multiplication by the real scalar potential times $\beta$, cancels in the charge. Indeed
\begin{equation}\label{eq:diagonal}
 2\operatorname{Im}\bigl(U_I^\dagger\beta\phi U_I\bigr)=0.
\end{equation}
To fix the sign and normalization, write $q_I=E_D(s,U_I)$. In flat coordinates the commuted Hamiltonian equation is
\[
 i\partial_t U_I=-i\alpha^a\partial_a U_I+(1-\phi)\beta U_I
       -\sum_{\substack{J+L\sim I\\|J|\ge1}}c_{IJL}(Z^J\phi)\beta U_L .
\]
Its current satisfies
\[
 \partial_t(U_I^\dagger U_I)+\partial_a(U_I^\dagger\alpha^a U_I)
 =-\sum_{\substack{J+L\sim I\\|J|\ge1}}c_{IJL}(Z^J\phi)\,2\operatorname{Im}(U_I^\dagger\beta U_L).
\]
The flux across $\Hh_s$ is $q_I$, since its graph has slope $v_a=x_a/t$, and the Jacobian is $dt\,dx=\eta\,ds\,dx$. Integrating the divergence identity gives
\begin{equation}\label{eq:chargeI}
 \frac{d}{ds}E_D(s,U_I)=-\sum_{\substack{J+L\sim I\\\abs J\ge1}}c_{IJL}
 \int_{\Hh_s}\eta(Z^J\phi)2\operatorname{Im}(U_I^\dagger\beta U_L)\,dx.
\end{equation}
For each word $|I|\le p$ and pair $J,L$, write $j=|J|$, $k=|L|$, so $j+k=|I|\le p$ and $j\ge1$. Let $B(U,V)=2\operatorname{Im}(U^\dagger\beta V)$.
The estimates below retain the individual factor $q_I^{1/2}$, before any summation over $I$.
\begin{enumerate}[label=\textbf{(\alph*)},leftmargin=2.0em]
\item \emph{All $k=0$ (including the top order $j=p$).} Lemma \ref{lem:geom}, H\"older's inequality, and \eqref{eq:hardy} give
\begin{equation}\label{eq:toptri}
 \int_{\Hh_s}\eta|Z^J\phi|\,|B(U_I,U_0)|\,dx
 \lesssim A\e s^{-3/2}q_I(s)^{1/2}\CC_p(s).
\end{equation}
More precisely, for a real scalar $f$, $k=|L|\le3$, and any measurable subset $E\subset\Hh_s$,
\begin{equation}\label{eq:localtri}
 \int_E \eta |f|\,|B(U_I,U_L)|\,dx
 \lesssim s^{-3/2}\PP_k q_I^{1/2}\|\eta f\|_{2,s}.
\end{equation}
Indeed, in the corresponding subset in $y$,
\begin{align*}
 \int_E\eta |f|\,|B(U_I,U_L)|\,dx
 &\le 2\int_{E_y}|f|\,|A_I|\,|A_L|\frac{dy}{u}\\
 &\le 2\PP_k q_I^{1/2}\left(\int |f|^2u^{-3}dy\right)^{1/2}
 \le 2s^{-3/2}\PP_k q_I^{1/2}\|\eta f\|_{2,s}.
\end{align*}
The last step uses $u^{-3}\le u^{-2}$ and $dx=s^3dy$. The right-hand side uses whole-slice norms; thus it also bounds the absolute value of the signed integral on any subset.
\item \emph{$1\le k\le3$.} The same factorization gives the stronger absolute-integrand estimate
$\int_E\eta|Z^J\phi|\,|B(U_I,U_L)|\,dx\lesssim A\e s^{-3/2+a_k}q_I^{1/2}\CC_j$ for any measurable $E\subset\Hh_s$. The nonlinear part of $\CC_j$ is weighted by $s^{1/2+a_j}$ and therefore its normalized exponent is $a_j+a_k\le a_p-2\delta$ when $j,k\ge1$.
\item \emph{$k\ge4$.} Put the wave factor in $L^\infty$ using \eqref{eq:hardy}:
\begin{equation}\label{eq:lowwave}
 \int_E\eta|Z^J\phi|\,|B(U_I,U_L)|\,dx\lesssim s^{-3/2}q_I^{1/2}\CC_{j+2}\DD_k
 \quad(E\subset\Hh_s).
\end{equation}
Here $j+2\le p-2$ and
\begin{equation}\label{eq:convex2}
 \frac{a_p-a_{j+2}-a_k}{\delta}\ge2j(k-2)-4\ge0
 \quad(j\ge1,k\ge4).
\end{equation}
Equality occurs only at $(p,j,k)=(5,1,4)$; its time integral is $\int_2^s\tau^{-1+a_5}d\tau\lesssim s^{a_5}/a_5$, which is finite after normalization. All other low-wave cross terms have a strictly positive margin.
\end{enumerate}
For clarity, if $|q_I'(s)|\le2q_I(s)^{1/2}g_I(s)$ with $g_I$ the sum of the nonnegative coefficients above, then for every $h>0$,
\[
 \frac{d}{ds}\sqrt{q_I+h}
 \le \frac{\sqrt{q_I}}{\sqrt{q_I+h}}g_I\le g_I.
\]
Integrate and let $h\downarrow0$ to obtain
$q_I(s)^{1/2}\le q_I(2)^{1/2}+\int_2^s g_I(\tau)\,d\tau$.
Only now sum over all $|I|\le p$; the zero-order term is conserved. The resulting inequality is
\begin{equation}\label{eq:Dbasic}
 \DD_p(s)\le C_0\e+C_NA\e\int_2^s\tau^{-3/2}\CC_p(\tau)\,d\tau
 +\mathcal R_p(s),\qquad p\ge1,
\end{equation}
where
\begin{equation}\label{eq:Rp}
 \mathcal R_p(s)\le C_NB_C(A+B_D)
 (\e^2+\e^3/\delta)s^{a_p}.
\end{equation}
For clarity, up to the finite word multiplicities, the mixed integrands contributing to $\mathcal R_p$ are bounded, for $j+k\le p$ and $j,k\ge1$, by
\[
\begin{cases}
 C_N A B_C(\e^2\tau^{-3/2+a_k}+\e^3\tau^{-1+a_j+a_k}),& k\le3,\\
 C_N B_D B_C(\e^2\tau^{-3/2+a_k}+\e^3\tau^{-1+a_{j+2}+a_k}),& k\ge4.
\end{cases}
\]
The first power is uniformly integrable because $a_k<1/4$. For either nonlinear power $-1+b$, the exponent comparisons above give $0<b\le a_p$; therefore
$\int_2^s\tau^{-1+b}d\tau\le\int_2^s\tau^{-1+a_p}d\tau\le s^{a_p}/a_p\le s^{a_p}/\delta$.
This includes the equality case $(p,j,k)=(5,1,4)$. Summing proves \eqref{eq:Rp}. At $p=1$, the remainder is absent.

For reference, the full preliminary bootstrap for the continuation argument is
\begin{equation}\label{eq:bootALL}
\begin{gathered}
 \DD_p\le B_D\e s^{a_p},\quad
 \WW_p\le B_W\e,\quad
 \CC_p\le B_C(\e+\e^2s^{1/2+a_p}),\\
 \PP_m\le A\e s^{a_m},\quad (p\le N,m\le3).
\end{gathered}
\end{equation}
\begin{proposition}[Simultaneous high-order closure]\label{prop:energyclosure}
Assume the finite-interval solution and initial-energy bounds of Lemma \ref{lem:bridge}, the rough Dirac and conformal bounds \eqref{eq:bootpre}, and the pointwise bounds $\PP_m\le A\e s^{a_m}$ for $0\le m\le3$ on $[2,S]$. The preliminary standard wave-energy bound in \eqref{eq:bootALL} is not needed as an input. If $B_D,B_C,B_W,A$ are selected as in Section \ref{sec:bootstrap} and $\e$ is sufficiently small, then the first three bounds in \eqref{eq:bootALL} improve by a factor of one half, uniformly for all $0\le p\le N$.
\end{proposition}
\begin{proof}
The zero-order Dirac charge is exactly conserved: $\DD_0(s)=\DD_0(2)\le C_0\e\le B_D\e/16$. Treat the zero-order wave energies separately, without dividing by $a_0=0$. From \eqref{eq:Fp}, \eqref{eq:we}, and \eqref{eq:ce}, using $\DD_0\le B_D\e$, we have (enlarging $C_N$ if necessary)
\[
 \WW_0(s)\le C_0\e+C_NAB_D\e^2,\qquad
 \CC_0(s)\le C_0\e+C_NAB_D\e^2s^{1/2}.
\]
Since $B_W\ge16C_0$, $B_C\ge16(C_0+C_NAB_D+C_N\Xi)$, and $C_N(AB_D+\Xi)\e\le B_W/16$, both estimates improve their respective bounds in \eqref{eq:bootALL} by at least a factor of one half. Thus the $p=0$ case is closed independently of the normalization and absorption at positive orders.
For each $p\ge1$, define
\begin{equation}\label{eq:Mp}
 \mathcal M_p(s)=\sup_{2\le\tau\le s}\tau^{-a_p}\DD_p(\tau).
\end{equation}
By \eqref{eq:Cresult},
\begin{equation}\label{eq:CusingM}
 \CC_p(s)\le C_0\e+C_NA\e\mathcal M_p(s)s^{1/2+a_p}
 +C_N\Xi\e^2s^{1/2+a_p-2\delta}\mathbf1_{p\ge2}.
\end{equation}
Fix $s\in[2,S]$ and insert \eqref{eq:CusingM} into \eqref{eq:Dbasic} with an arbitrary endpoint $\sigma\in[2,s]$. In the integrals use $\mathcal M_p(\tau)\le\mathcal M_p(s)$ for $\tau\le\sigma$. Divide the resulting estimate for $\DD_p(\sigma)$ by $\sigma^{a_p}$, using $\int_2^\sigma\tau^{-1+a_p}d\tau\le\sigma^{a_p}/a_p$ and $a_p\ge\delta$, and then take the supremum over $\sigma\in[2,s]$. The rough Dirac bootstrap ensures that this supremum is finite. This gives
\begin{align}\label{eq:Mn}
 \mathcal M_p(s)\le{}&C_0\e+
 \frac{C_NA^2\e^2}{\delta}\mathcal M_p(s)
 +C_NA\e^2\notag\\
 &+C_NB_C(A+B_D)(\e^2+\e^3/\delta)
 +C_NA\Xi\e^3/\delta.
\end{align}
Under the stronger explicit choices \eqref{eq:constants}, \eqref{eq:smallconditions}, and \eqref{eq:smallconditions2} below, the coefficient of $\mathcal M_p$ is at most $1/16$ and the remaining nonlinear terms are at most $B_D\e/16$. Since $C_0\le B_D/16$, it follows that $\mathcal M_p\le(2/15)B_D\e<\frac12 B_D\e$. Feeding this estimate back into \eqref{eq:Cresult} gives
$\CC_p(s)\le C_0\e+C_N(AB_D+\Xi)\e^2s^{1/2+a_p}$, which is at most $\frac12B_C(\e+\e^2s^{1/2+a_p})$ by the prescribed choice of $B_C$. Finally \eqref{eq:Wresult} gives $\WW_p\le\frac12 B_W\e$ after decreasing $\e$. All bounds are uniform in $p$ because $N$ is fixed.
\end{proof}

\section{Choice of constants, initial slice, and continuation}\label{sec:bootstrap}
We now put all inequalities into a single continuation argument and record the dependencies, rather than declaring a formal Gronwall inequality closed.

\begin{lemma}[Uniform selection of constants]\label{lem:constants}
There exist constants $B_D,\allowbreak B_W,\allowbreak B_C,\allowbreak A>1$ depending only on $N$, followed by a threshold $\e_0(N,\delta)>0$, such that the combined bootstrap \eqref{eq:bootALL} improves by a strict fixed factor for all $2\le s\le S$, independent of $S$.
\end{lemma}
\begin{proof}
Let $C_0=C_0(N)$ dominate all initial slice, jet, and weighted amplitude constants from Lemma \ref{lem:bridge}; let $C_N$ be a single sufficiently enlarged constant dominating all the $N$-dependent coefficients in the preceding inequalities, including finite sums and the fixed numerical factors. Likewise take $c_{\rm pt}\ge1$ to dominate the low-order linear pointwise constants. Select constants in the following noncircular order:
\begin{equation}\label{eq:constants}
 B_D\ge16C_0,\qquad
 A\ge32c_{\rm pt}B_D,
 \qquad \Xi=B_D(A+B_D),
\end{equation}
\begin{equation}\label{eq:constants2}
 B_C\ge16(C_0+C_N AB_D+C_N\Xi),
 \qquad B_W\ge16C_0.
\end{equation}
Set $\Lambda=1+A+B_D+B_C+B_W$ and then choose $0<\e\le\e_0$ sufficiently small that
\begin{equation}\label{eq:smallconditions}
 C_NA^2\e^2\delta^{-1}\le\tfrac1{16},\quad
 C_N\Lambda^3\e\delta^{-1}\le A/16.
\end{equation}
\begin{equation}\label{eq:smallconditions2}
 C_N\bigl[A\e+B_C(A+B_D)(\e+\e^2/\delta)
  +A\Xi\e^2/\delta\bigr]\le B_D/16,
\end{equation}
\begin{equation}\label{eq:smallconditions3}
 C_N(AB_D+\Xi)\e\le B_W/16,
 \qquad C_NB_DB_C(\e+\e^2)\le A/16.
\end{equation}
All constants are fixed before $\e$ is chosen; hence such $0<\e_0(N,\delta)\le1$ exists. The global $\Lambda$ dominates $\Lambda_{\rm pt}$ from Proposition \ref{prop:Pclosure}. Proposition \ref{prop:Pclosure} now improves the four $\PP_m$ inequalities, while Proposition \ref{prop:energyclosure} improves all $\DD_p,\WW_p,\CC_p$ inequalities. The improvement constants are strict and uniform in $S$; the continuation argument below shows that the bootstrap persists globally.
\end{proof}

\begin{lemma}[Transfer from $t=2$ to $\Hh_2$ and early retarded source]\label{lem:bridge}
Let smooth data satisfy \eqref{eq:data}. There is a fixed $T_*=5/2$ and a small-data local solution on $[2,T_*]$ with
\begin{equation}\label{eq:finitebridge}
 \sup_{2\le t\le T_*}\Big(\|\psi(t)\|_{H^{N+2}}+\|\phi(t)\|_{H^{N+3}}+\|\partial_t\phi(t)\|_{H^{N+2}}\Big)\le C_N\varepsilon.
\end{equation}
Consequently $\DD_p(2)+\WW_p(2)+\CC_p(2)\le C_N\varepsilon$ for every $p\le N$ and $\PP_m(2)\le C_N\varepsilon$ for $m\le3$. The contribution to any fixed-order retarded wave solution from a source supported in $2\le t\le T_*$ and $r\le t-1$, with $\|F\|_{L^\infty}\le C_N\varepsilon^2$, obeys $C_N\varepsilon^2(1+t)^{-1}$ globally, after increasing $C_N$ for the finite interval $t\le2T_*$.
\end{lemma}
\begin{proof}
Set $M=N+2$. The Dirac equation is symmetric hyperbolic in Hamiltonian form; the wave equation is reduced to a first-order system for $(\phi,\partial_t\phi,\nabla_x\phi)$. The nonlinearities are polynomial and contain no derivatives of these first-order unknowns. The usual local symmetric-hyperbolic energy inequality, using the $H^M(\R^3)$ algebra property, gives a bound
\[
 Y(t)\le C_N\e+C_N\int_2^t (Y(\tau)+Y(\tau)^2)\,d\tau ,
\]
where $Y=\|\psi\|_{H^M}+\|\phi\|_{H^{M+1}}+\|\partial_t\phi\|_{H^M}$; the $L^2$ part of $\phi$ is controlled by integrating its velocity. Standard local existence and continuation in this norm, followed by the finite-interval inequality, give \eqref{eq:finitebridge} for $\e$ sufficiently small. Smoothness persists by higher-order tame energy estimates on the fixed interval. Finite propagation gives $r\le t-1$. Moreover the equations imply the following uniform bounds for the mixed Cauchy jets:
\begin{equation}\label{eq:initial-jets}
 \begin{aligned}
 \max_{0\le q\le M}\|\partial_t^q\psi(t)\|_{H^{M-q}}&\le C_N\e,\\
 \max_{0\le q\le M+1}\|\partial_t^q\phi(t)\|_{H^{M+1-q}}&\le C_N\e .
 \end{aligned}
\end{equation}
To make the induction simultaneous, start with the spatial bounds for the spinor at time-jet order zero and the wave at orders zero and one. Given spinor jets up to order $q$ and wave jets up to order $q+1$, use the Dirac equation to obtain the spinor jet of order $q+1$ (using only jets of order at most $q$ in its products), and $\partial_t^2\phi=\Delta_x\phi+\bar\psi\psi$ for the wave jet of order $q+2$ (using spinor jets at most $q$). Continue for $0\le q\le M-1$. The linear spatial derivatives consume exactly one Dirac derivative or two wave derivatives. Each differentiated product on the right uses lower time jets of total spacetime order at most $M-1$; after applying the spatial derivatives in the norm, the smaller-order factor has at least two unused spatial Sobolev derivatives and can be placed in $L^\infty$, while the other is in $L^2$. Thus the nonlinear terms are $O_N(\e^2)$ in the required norms. Starting with the given $q=0$ Dirac and $q=0,1$ wave bounds proves both recursions.

The intersection of $\Hh_2$ with $\calK$ is $r\le3/2$, $2\le t\le5/2$. For all $|I|\le N$, \eqref{eq:initial-jets} and $H^2_x\hookrightarrow L^\infty_x$ bound $\widehat Z^I\psi$, $Z^I\phi$, and each $\partial_\mu Z^I\phi$ pointwise on the finite strip and on its intersection with the hyperboloid by $C_N\e$. Indeed the differential orders are at most $N$ for the spinor and $N+1$ for the first derivatives of the wave, leaving the two required spatial derivatives; all vector-field coefficients there are bounded. This is a pointwise trace argument, not a restriction of a flat-time $L^2$ bound to a tilted slice. The flux matrices and conformal multiplier are bounded on this intersection of finite $dx$ volume, proving the initial energy estimates. Lemma \ref{lem:spinSob} bounds $\PP_m(2)$ for $m\le3$.

The local solution is identically zero on the exterior open set $r>t-1$, so smoothness implies that its jets vanish on the characteristic boundary from both sides. Define Cauchy data on the rest of the complete hyperboloid (including $t>5/2$) to be zero, with the wave's normal derivative defined by the restriction of the local solution on the supported part and by zero elsewhere. The resulting data are smooth, and the first-order wave variables satisfy the compatibility constraints. The bounds on the flat-time jets also show that the initial Cauchy data of every commuted wave needed in Section \ref{sec:pointwise} are compactly supported and have the required $O_N(\e)$ norms; these are the actual jets of the nonlinear solution.

For the early source, Duhamel's formula is
$w_{\rm early}(t,x)=(4\pi)^{-1}\int_2^{\min(t,T_*)}(t-\tau)\int_{S^2}F(\tau,x+(t-\tau)\omega)\,d\omega\,d\tau$. For $t\ge2T_*$, the relevant sphere of radius $t-\tau$ intersects the bounded source ball in a surface patch of area $O(1)$ uniformly in its center, so the angular integral is $O((t-\tau)^{-2})$; multiplication by $(t-\tau)$ gives $O(t^{-1})$. For $2\le t\le2T_*$, the formula and the finite support/regularity give a uniform $O(\varepsilon^2)$ bound, which is also $O(\varepsilon^2(1+t)^{-1})$ after changing the fixed constant. For a commuted wave one applies this estimate to the early part of its already commuted source; no derivatives of the time cutoff are used.
\end{proof}

\begin{proof}[\textbf{\upshape Proof of Theorem \ref{thm:main} (Part I: Global continuation)}]
\leavevmode\par\noindent
We prove global continuation and the hyperboloidal energy estimates. Lemma \ref{lem:bridge} supplies smooth Cauchy data on the complete $\Hh_2$. We solve forward with $s$ as time, not with an a priori maximal flat-time strip. In $(s,x)$ coordinates the physical operators are
\[
 \partial_t=\frac ts\dsx,\qquad
 \partial_{x_a}\big|_t=\partial_{x_a}\big|_s-\frac{x_a}{s}\dsx .
\]
In these coordinates the normal matrix of the Dirac Hamiltonian equation is $(t/s)G$, which is positive. For the wave one can use the first-order variables $(\phi,\partial_t\phi,\nabla_x\phi)$. In physical coordinates their system has symmetric principal matrices with directional speeds $0,\pm1$. Under the above change the normal matrix is $(t/s)(I-v_a\mathbb A^a)$, positive since the directional matrix $v_a\mathbb A^a$ has operator norm at most $|v|<1$ (where $\mathbb A^a$ are the wave principal matrices). The initialized wave-gradient constraints propagate: in physical coordinates $\partial_t(\phi_a-\partial_a\phi)=0$ when $\phi_t$ and $\phi_a$ are evolved by the first-order reduction, and compatibility holds on the spacelike initial surface with the prescribed normal derivative: the restricted tangential derivative is $\underline\partial_a\phi=\phi_a+v_a\phi_t$. Together with the equation $\partial_t\phi=\phi_t$, this entails $\partial_a\phi=\phi_a$ there.

Fix a finite target $S_0>2$ and set $R_0=(S_0^2-1)/2$. The support property to be propagated is $r\le t-1$, which on $2\le s\le S_0$ implies $r\le R_0$. We obtain a local solution with this property as follows. Choose $R>R_0+2$ and a smooth cutoff $\chi_R(x)$ equal to one for $|x|\le R$ and zero for $|x|\ge R+1$. For either first-order system, write the transformed principal matrices as $A^0(s,x)$ (normal) and $A^a(s,x)$ (spatial), all Hermitian. Use the extended matrices
\[
 \widetilde A^0=\chi_R A^0+(1-\chi_R)I,\qquad
 \widetilde A^a=\chi_R A^a,
 \qquad 0\le\chi_R\le1.
\]
Extend the lower-order terms with the same cutoff, retaining their original form for $|x|\le R$ and preserving that the zero field is a solution. On the fixed range $[2,S_0]$ the normal matrices are uniformly positive on $|x|\le R+1$, so the extended normal matrix is uniformly positive everywhere by convexity. All extended coefficients, inverses of the normal matrices, and their needed derivatives are uniformly bounded. No uniform positivity on the unbounded physical hyperboloid is used.

Start on any slice $s=s_0$ on which smooth data are supported in $r\le t(s_0,x)-1$ (in particular the data of Lemma \ref{lem:bridge} at $s_0=2$). The standard symmetric-hyperbolic local theory yields a solution for the extended coefficients on a short interval in $s$. Its coordinate propagation speed is bounded by a constant depending only on the fixed extended matrices; by shortening the step, finite propagation keeps its entire support in $|x|<R-1$, leaving a vacuum collar before the coefficient cutoff. Hence it satisfies the original physical equations on its support, and the zero exterior satisfies them as well. In the region with unchanged coefficients, propagation is along or within the physical Minkowski null cone; every future causal curve has nonincreasing $r-t$. Domain of dependence therefore preserves $r\le t-1$ on the short step. This proves the support property, rather than presupposing it for a solution of the extended system. The propagated support stays inside $R_0$, and the same vacuum collar and speed bound can be used at every subsequent slice. Iteration as long as the local continuation norm stays finite yields the physical solution on its hyperboloidal domain; the wave-gradient constraints propagate there, and uniqueness gives agreement with the initial flat-time solution on the overlap. In particular the finite-domain retarded representation of Section \ref{sec:pointwise} is valid at every step and uses no solution beyond the constructed interval.

Select the constants of Lemma \ref{lem:constants}. By continuity, \eqref{eq:bootALL} holds on an initial hyperboloidal time interval and is improved by Propositions \ref{prop:Pclosure} and \ref{prop:energyclosure}. If the maximal such interval had finite endpoint $S_*<\infty$, fix a target $S_0>S_*$ in the preceding extension construction. The bounds and uniform positive normal matrix on this fixed range would bound the Cauchy norm on the $s$-slices: $\|\psi\|_{H_x^N}$, $\|\phi\|_{H_x^{N+1}}$ and the $H_x^N$ norm of its normal time derivative. Indeed, on the fixed ball $G\ge c(S_0)I_4$, $\eta\ge c(S_0)>0$, and every coordinate derivative along $\Hh_s$ of order at most $N$ is a bounded-coefficient combination of ordinary spacetime derivatives of no larger order. Thus $\DD_N$ bounds the ordinary $H_x^N$ norm of the restricted spinor. For the wave, \eqref{eq:EW} controls $\eta\partial_t\partial^\alpha\phi$ and $\underline\partial_a\partial^\alpha\phi$ for $|\alpha|\le N$; since $\eta$ is bounded below, these control the restricted first derivatives through order $N$, including the physical first-order wave variables and the coordinate normal derivative. The remaining zero-order $L^2$ norm is bounded by \eqref{eq:hardy} and $\CC_0$. Hence $\|\phi\|_{H_x^{N+1}}$ and the $H_x^N$ norms of all wave first derivatives are bounded. These bounds control the symmetric-hyperbolic continuation norm uniformly on the finite interval. If smooth data are used, tame differentiated energy estimates on the fixed compact region propagate any additional regularity once this high Cauchy norm is bounded. The uniform local continuation time at that norm precludes the finite endpoint; the strict improvements also preclude loss of the bootstrap. Thus $s_{\max}=\infty$ and \eqref{eq:mainenergy} and \eqref{eq:Ptarget} hold for all $s\ge2$. Every point of the support with $t\ge5/2$ lies on one of these slices since $s^2\ge2t-1\ge4$; the early region is covered by the short flat-time solution. This yields the global flat-time solution, by uniqueness, without assuming any complete hyperboloid exists in a maximal flat-time strip. Hence global existence, uniqueness and the hyperboloidal bounds \eqref{eq:mainenergy} are established. This completes Part I of the proof of Theorem \ref{thm:main}.
\end{proof}

\section{Loss-free pointwise decay}\label{sec:decay}
For Part II of the proof of Theorem \ref{thm:main}, we use the global estimates obtained in Part I to sharpen the uncommuted decay. The wave bound is obtained first; the time-translation amplitude then gives the ordinary spinor decay without a light-cone weight loss.
The improved weight $u$ in \eqref{eq:Pm} is decisive. Lemma \ref{lem:waveSrc} and the zero-order estimate of Proposition \ref{prop:Pclosure} give
\begin{equation}\label{eq:sharp-source}
 |\bar\psi\psi|\lesssim\e^2\eta^2s^{-3}=\e^2t^{-2}s^{-1}
 \lesssim\e^2t^{-5/2}(t-r)^{-1/2}.
\end{equation}
Lemma \ref{lem:retarded} at $\mu=\nu=1/2$, the homogeneous wave estimate for compact data, and Lemma \ref{lem:bridge} imply
\begin{equation}\label{eq:wavefinal}
 |\phi|\lesssim\e t^{-1},\qquad |\phi-\phi_{\mathrm{hom}}|\lesssim\e^2t^{-1},
\end{equation}
where $\phi_{\mathrm{hom}}$ is the homogeneous wave with the original wave Cauchy data at $t=2$. This is sharper than the conformal-energy Sobolev bound, which is still used at high orders.

\begin{lemma}[Differentiated wave factor]\label{lem:waveTranslation}
If $1\le j=|\alpha|\le N$, with $\alpha$ a pure translation multi-index, then
\begin{equation}\label{eq:waveTranslationL2}
 \|\eta\partial^\alpha\phi\|_{2,s}\lesssim\WW_{j-1}(s)\lesssim\e.
\end{equation}
If $j+1\le N$, then
\begin{equation}\label{eq:waveTranslationLinfty}
 \|\partial^\alpha\phi\|_{\infty,\Hh_s}\lesssim s^{-3/2}\WW_{j+1}(s)\lesssim\e s^{-3/2}.
\end{equation}
\end{lemma}
\begin{proof}
Write $\partial^\alpha\phi=\partial_\mu f$ with $f$ of translation order $j-1$. The standard wave flux controls $\eta\partial_t f$ and $\underline\partial_a f$; since $\eta\partial_af=\eta\underline\partial_af-v_a\eta\partial_tf$, this proves \eqref{eq:waveTranslationL2}. Apply \eqref{eq:scaleSob} to $\eta\partial_\mu f$. Commuting two boosts past the ordinary derivative uses $[L_a,\partial_\mu]$ equal to a constant linear combination of translations, while $L_a\eta=-v_a\eta$. Thus $t^{3/2}\eta|\partial_\mu f|\lesssim\WW_{j+1}$. Division by $\eta$ costs $(s\sqrt t)^{-1}$, which is bounded by $s^{-3/2}$.
\end{proof}

\begin{lemma}[Uniform weighted time-translation amplitude]\label{lem:timeamp}
For the time translation $U=\partial_t\psi$, let $A_U=s^{3/2}SU$. Then $\|uA_U(s)\|_\infty\lesssim\e$.
\end{lemma}
\begin{proof}
The commuted equation has only one inhomogeneous commutator source in $\mathcal F_U$, namely $-(\partial_t\phi)\beta A_0$. Apply the exact normal form \eqref{eq:sharp} with $m=1$. By Lemma \ref{lem:remainder}, all terms except $\mathcal F_U$ have integrable weighted norms with integral $O(\e)$, and the near-identity correction is bounded by $O(\e)$; the initial amplitude has the same bound. By Lemma \ref{lem:waveTranslation} and $\PP_0\lesssim\e$,
\[
 \int_2^\infty\|u(\partial_t\phi)\beta A_0\|_\infty\,ds
 \lesssim\e^2\int_2^\infty s^{-3/2}\,ds\lesssim\e^2.
\]
The propagator of the Hermitian matrix $(1-\phi)\beta$ is unitary pointwise in $y$. Duhamel and removal of the correction give the claim.
\end{proof}

\begin{proof}[\textbf{\upshape Proof of Theorem \ref{thm:main} (Part II: Loss-free pointwise decay)}]
\leavevmode\par\noindent
The wave estimate in \eqref{eq:maindecay} is already established in \eqref{eq:wavefinal}. To obtain the spinor estimate, observe that by $uA_U=t^{3/2}QU$ and $\|Q\|\le\sqrt2$, Lemma \ref{lem:timeamp} gives $|G\partial_t\psi|\lesssim\e t^{-3/2}$. Moreover \eqref{eq:QSharp} and $\eta^2 I\le2G$ imply
\[
 t^{-1}|L_a\psi|\lesssim s^{-1}t^{-3/2}\DD_3(s)
 \lesssim\e t^{-3/2}s^{-1+a_3}.
\]
Here $L_a=\widehat L_a+\alpha^a/2$ and the zero-order correction is bounded in the same weighted estimate. The first-order Dirac equation itself reads
\[
 (1-\phi)\psi=i\beta G\partial_t\psi+\frac{i\gamma^a}{t}L_a\psi.
\]
Since $|\phi|\le1/2$ after shrinking the smallness threshold, and $a_3<1$, we conclude $|\psi|\lesssim\e t^{-3/2}$ throughout the wedge. The finite initial slab follows from Lemma \ref{lem:bridge}. This proves both bounds in \eqref{eq:maindecay} and completes Part II of the proof of Theorem \ref{thm:main}.
\end{proof}

\section{Uniform physical energies and wave scattering}\label{sec:physical}
The remaining assertion of Theorem \ref{thm:main} is the uniform flat-slice estimate \eqref{eq:physical}. The following two propositions establish this assertion, after which we give the separate proof of Theorem \ref{thm:scatter}.

Unlike boosts, translations commuting the scalar potential always produce an ordinary derivative of $\phi$ in the inhomogeneous commutator source. This distinction removes the borderline conformal-energy growth from the pure translation estimates.

\begin{proposition}[Uniform translation charges on hyperboloids]\label{prop:transenergy}
\[
 \sup_{s\ge2}\sum_{|\alpha|\le N}E_D(s,\partial^\alpha\psi)^{1/2}\lesssim\e.
\]
\end{proposition}
\begin{proof}
For $U=\partial^\alpha\psi$ and $p=|\alpha|\ge1$, the source in the current identity is a sum of terms $fV=(\partial^\beta\phi)(\partial^\gamma\psi)$ with $j=|\beta|\ge1$, $k=|\gamma|$, and $j+k=p$. The diagonal scalar term cancels. If $k\le3$, \eqref{eq:localtri} and \eqref{eq:waveTranslationL2} bound the absolute spatial integral by
\begin{equation}\label{eq:trflowlow}
 C\e^2s^{-3/2+a_k}E_D(s,U)^{1/2}.
\end{equation}
If $k\ge4$, then $j+1\le N$ and \eqref{eq:waveTranslationLinfty} with \eqref{eq:trilinear} bounds it by
\begin{equation}\label{eq:trflowhigh}
 C\e s^{-3/2}\DD_k(s)E_D(s,U)^{1/2}\lesssim\e^2s^{-3/2+a_k}E_D(s,U)^{1/2}.
\end{equation}
Both inequalities also apply to the integral over any subset of $\Hh_s$, with the right-hand sides taken on the whole slice. Integrating the individual charge square-root inequality (regularized at zero) uses $a_k\le a_N<1/4$, hence $s^{-3/2+a_k}$ is integrable. The initial charge is $O(\e)$, and the zero-order charge is conserved. Summation proves the proposition.
\end{proof}

\begin{proposition}[Flat-slice flux bounds]\label{prop:flatenergy}
The bound \eqref{eq:physical} holds. In addition, the flat-slice Lorentz-commuted Dirac norms are bounded by $\sum_{|I|\le p}\|\widehat Z^I\psi(t)\|_2\lesssim\e t^{a_p}$.
\end{proposition}
\begin{proof}
Take $T\ge5/2$ and define the truncated domain and its hyperboloidal sections by
\[
 \Omega_T=\{(t,x)\in\calK:s\ge2,\ t\le T\},\qquad
 E_s(T)=\Hh_s\cap\{t\le T\}\cap\calK.
\]
Apply the divergence theorem on $\Omega_T$. The lateral flux vanishes by the smooth zero extension; $T\ge5/2$ includes the entire supported initial hyperboloid. The volume element is $dt\,dx=\eta\,ds\,dx$, so spacetime integrals decompose into integrals on $E_s(T)$, $2\le s\le T$. For a pure translation spinor $U$ the integrand of each commutator term has the bound
\[
 \int_{E_s(T)}\eta|\partial^\beta\phi|\,|B(U,\partial^\gamma\psi)|\,dx
 \lesssim\e^2s^{-3/2+a_k}E_D(s,U)^{1/2},\qquad k=|\gamma|,
\]
by \eqref{eq:localtri} or \eqref{eq:trilinear}, as used in \eqref{eq:trflowlow}--\eqref{eq:trflowhigh}. This is an estimate of the absolute integrand on a subset by whole-slice norms, not a restriction of a signed whole-slice charge derivative. The uniform translation charge just proved bounds the last factor by $C\e$. Consequently the flat charge squared is at most $C\e^2+C\e^3\int_2^\infty s^{-3/2+a_N}\,ds$. For the wave, the standard stress tensor contracted with $\partial_t$ has flat flux $\|\partial Z^I\phi(T)\|_2^2$ (up to a fixed normalization), initial flux $E_W(2,Z^I\phi)$, and spacetime source $(Z^I\bar\psi\psi)\partial_t Z^I\phi$. Its absolute spacetime integral is bounded by
\begin{align*}
 &C\int_2^T\int_{E_s(T)}|Z^I(\bar\psi\psi)|\,|\eta\partial_t Z^I\phi|\,dx\,ds\\
 &\qquad\le C\int_2^T \|Z^I(\bar\psi\psi)\|_{2,s}\|\eta\partial_t Z^I\phi\|_{2,s}\,ds
 \lesssim\e^3\int_2^\infty s^{-3/2+a_N}\,ds,
\end{align*}
using \eqref{eq:Fp} and \eqref{eq:Wresult}. This gives \eqref{eq:physical}; the early slab is harmless.

For the additional polynomial flat bound, use the same Dirac flux identity for all words $I$, with the absolute-integrand estimates \eqref{eq:toptri}, \eqref{eq:localtri}, and \eqref{eq:lowwave} on $E_s(T)$ prior to taking square roots, and $\DD_p(s)\lesssim\e s^{a_p}$. For $p\ge1$ the $k=0$ term and both mixed cases are bounded by $C\e^3s^{-3/2+2a_N}$ plus $C\e^4s^{-1+2a_p}$, by the convex gaps. Integrating gives $C_{N,\delta}\e^2 T^{2a_p}$ for the squared flat flux; $p=0$ is exact charge conservation.
\end{proof}

\begin{proof}[\textbf{\upshape Proof of Theorem \ref{thm:main} (Part III: Uniform physical energies)}]
\leavevmode\par\noindent
Proposition \ref{prop:transenergy} gives uniform translation charges on the hyperboloids, and Proposition \ref{prop:flatenergy} gives precisely the flat-slice bound \eqref{eq:physical}. Together with Part I in Section \ref{sec:bootstrap}, which gives the global solution and \eqref{eq:mainenergy}, and Part II in Section \ref{sec:decay}, which gives \eqref{eq:maindecay}, this establishes every assertion of Theorem \ref{thm:main}.
\end{proof}

\begin{proof}[\textbf{\upshape Proof of Theorem \ref{thm:scatter} (Wave scattering in differentiated energy)}]
\leavevmode\par\noindent
The argument uses only Theorem \ref{thm:main}, not the asymptotic profile analysis of the next section.

For integer $N$, the standard tame Sobolev multiplication inequality and \eqref{eq:physical}, \eqref{eq:maindecay} yield
\[
 \|\bar\psi\psi(t)\|_{H^N}\lesssim\|\psi(t)\|_\infty\|\psi(t)\|_{H^N}
 \lesssim\e^2t^{-3/2}.
\]
Let $\mathcal E_N=(\dot H^1\cap\dot H^{N+1})\times H^N$ with the equivalent norm given by $\|\nabla f\|_{H^N}^2+\|g\|_{H^N}^2$ under a square root, and denote the free wave group by $\mathcal U(t)$ and the Cauchy state by $X(t)=(\phi(t),\partial_t\phi(t))$. The displacement space is taken in the usual homogeneous Sobolev representative (in particular $\dot H^1\hookrightarrow L^6$). The group is unitary in this energy norm by the Fourier sine--cosine formula. The integral
\[
 X_+=X(2)+\int_2^\infty\mathcal U(2-\tau)(0,\bar\psi\psi(\tau))\,d\tau
\]
converges in $\mathcal E_N$ by the preceding $L^1_tH^N_x$ source bound. Thus $X_+$ is the real free scattering state at the reference time $t=2$, not the state at time zero. Define the real free wave from $X_{\mathrm{free}}(t)=\mathcal U(t-2)X_+$. Subtracting the Duhamel formula for $X(t)$ gives a tail bounded by $C\e^2\int_t^\infty\tau^{-3/2}d\tau\lesssim\e^2t^{-1/2}$, which proves \eqref{eq:scatter}. This estimate neither requires nor implies $L^2$ scattering for $\phi$ itself.
\end{proof}

\section{Timelike asymptotics and the wave \texorpdfstring{$L^2$}{L2} obstruction}\label{sec:asymptotic}
\begin{proof}[\textbf{\upshape Proof of Theorem \ref{thm:obstruction}}]
\leavevmode\par\noindent
We give a forward construction based on the global estimates already established. The proof proceeds in four steps. The phase-renormalized source is obtained before identifying the wave profile. This makes the argument independent both of Theorem \ref{thm:scatter} and of the backward construction in \cite{Borges}. The first step uses only the normal form known from the global argument. In this section constants may depend on $N,\delta$; constants with subscript $\rho$ may also depend on a fixed compact velocity ball of radius $\rho<1$.

\subsection{Step 1: Phase-renormalized source limit}
Define
\[
 \theta(s,y)=\int_2^s(1-\phi(\sigma u,\sigma y))\,d\sigma,
 \qquad B(s,y)=e^{i\beta\theta(s,y)}A_0^\sharp(s,y).
\]
Using \eqref{eq:sharp} with $I=0$ and the reality of $\phi$ gives
\begin{equation}\label{eq:Bode}
 \dsy B=-i e^{i\beta\theta}R_0,
 \qquad R_0=\sum_{q=1}^4R_0^{(q)}.
\end{equation}
Reading the pointwise powers of $s$ in Lemma \ref{lem:remainder} (rather than only their integrated bounds), the global bootstrap and $a_N<1/4$ give
\begin{equation}\label{eq:tail}
 \|uR_0(s)\|_\infty\lesssim\e s^{-3/2},
 \quad \|u(A_0^\sharp-A_0)(s)\|_\infty\lesssim\e s^{-1+a_3}.
\end{equation}
The constants are uniform for $0<\e\le\e_0$. The unitary factor in \eqref{eq:Bode} thus yields $b_\infty(y)=\lim_{s\to\infty}B(s,y)$ in weighted uniform norm, with
\begin{equation}\label{eq:bprofile}
 \|ub_\infty\|_\infty\lesssim\e,\qquad
 \|u(e^{i\beta\theta}A_0-b_\infty)(s)\|_\infty\lesssim\e s^{-1/2}.
\end{equation}
The limit is continuous by uniform convergence on compact sets. Define the real function $F_\infty=b_\infty^\dagger\beta b_\infty$. Because $\beta$ commutes with the phase, the scalar source satisfies on \emph{all} of $\Hh_s$, using zero extension outside the support,
\begin{equation}\label{eq:Fprofile}
 \left|s^3\bar\psi\psi(su,sy)-F_\infty(y)\right|
 \lesssim \e^2u^{-2}s^{-1/2},\qquad |F_\infty(y)|\lesssim\e^2u^{-2}.
\end{equation}
In particular this is a nonoscillating source, not an oscillatory quadratic remainder. For the rest-energy projections $P_\pm^0=(I\pm\beta)/2$, $F_\infty=|P_+^0b_\infty|^2-|P_-^0b_\infty|^2$. Its sign is not fixed, but it need not vanish.

\subsection{Step 2: Retarded rescaling and the profile on the velocity ball}
For $v\in B_1$, $0\le\lambda\le1$ and $\omega\in S^2$ write
\[
 z=v+(1-\lambda)\omega,\qquad q=\lambda^2-|z|^2
 =2\lambda-1-|v|^2-2(1-\lambda)v\cdot\omega.
\]
On $|v|\le\rho<1$, $\partial_\lambda q=2(1+v\cdot\omega)\ge2(1-\rho)$. If $q>0$, the triangle inequality gives $\lambda>(1-|v|)/2$. Define
\begin{equation}\label{eq:profile-int}
 w_\infty(v)=\frac1{4\pi}\int_0^1\!\int_{S^2}
 (1-\lambda)\mathbf1_{q>0}\,q^{-3/2}F_\infty(z/\sqrt q)\,d\omega\,d\lambda.
\end{equation}
Here and in the analogous integrals below, an expression involving $\mathbf1_{q>0}$ and $z/\sqrt q$ or a negative power of $q$ is defined piecewise to be zero where $q\le0$; no square root of a nonpositive $q$ is evaluated. This integral is absolutely convergent on every compact velocity ball: $u(z/\sqrt q)=\lambda/\sqrt q$, so its integrand is bounded by $C\e^2(1-\lambda)\lambda^{-2}q^{-1/2}\mathbf1_{q>0}$. Monotonicity of $q$ supplies a uniform bound on the integral of $q^{-1/2}$ for $|v|\le\rho$. The integral is continuous in $v$: restrict first to $q\ge h>0$ and use dominated convergence (the boundary $q=h$ has measure zero); the discarded integral is $O_\rho(\e^2\sqrt h)$ uniformly, then let $h\downarrow0$.

Kirchhoff's formula applied to the zero-data part of the wave at $(t,tv)$ and the rescaling $\tau=t\lambda$ give, after multiplication by $t$,
\[
 t(\phi-\phi_{\mathrm{hom}})(t,tv)
 =\frac1{4\pi}\int_{2/t}^1\!\int_{S^2}(1-\lambda)
 t^3(\bar\psi\psi)(t\lambda,tz)\,d\omega\,d\lambda.
\]
The source vanishes for $q\le0$. For $|v|\le\rho$, $q>0$ implies $t\lambda\ge t(1-\rho)/2$, so the short early slab is absent for $t$ sufficiently large. On $q\ge4/t^2$ the source point has hyperboloidal time $s'=t\sqrt q\ge2$; use \eqref{eq:Fprofile} to subtract the integrand of \eqref{eq:profile-int}. The error is bounded in absolute value by
\[
 C\e^2t^{-1/2}(1-\lambda)\lambda^{-2}q^{-3/4}.
\]
Its integral is $O_\rho(\e^2 t^{-1/2})$ since the exponent $3/4$ is less than one. On $0<q<4/t^2$, the physical source is zero for sufficiently large $t$ because support requires $(t\lambda)^2-|tz|^2\ge2t\lambda-1\ge4$. The omitted limit integrand integrates to $O_\rho(\e^2t^{-1})$. Finally, by the three-dimensional Huygens principle, the homogeneous compact-data wave vanishes at $(t,tv)$ for all sufficiently large $t$, uniformly on $|v|\le\rho$. This proves \eqref{eq:timelike}. Passing to the limit in the global estimate \eqref{eq:wavefinal} for the zero-data part proves $\|w_\infty\|_\infty\lesssim\e^2$ (with no $\rho$-dependence).

Let $\Phi_\infty(y)=u(y)^{-1}w_\infty(y/u(y))$ and use the sign convention $\Delta_{\mathbb H}=\operatorname{div}_h\nabla_h$ for the Laplace--Beltrami operator of the metric \eqref{eq:hmetric}. The wave equation on the unit hyperboloid gives, in the distributional sense,
\begin{equation}\label{eq:elliptic-profile}
 (-1-\Delta_{\mathbb H})\Phi_\infty=F_\infty.
\end{equation}
Indeed on the open future timelike cone use rescaling $\phi_T(\tau,z)=T\phi(T\tau,Tz)$, $\sigma=(\tau^2-|z|^2)^{1/2}$. Equation \eqref{eq:timelike} gives locally uniform convergence to $\sigma^{-1}\Phi_\infty(z/\sigma)$, while \eqref{eq:Fprofile} gives locally uniform convergence of $T^3\bar\psi\psi(T\tau,Tz)$ to $\sigma^{-3}F_\infty(z/\sigma)$. Pass to distributions in the rescaled wave equation, and use $-\Box=\partial_\sigma^2+3\sigma^{-1}\partial_\sigma-\sigma^{-2}\Delta_{\mathbb H}$. The identity follows without presupposing differentiability of the limiting profile. This agrees with the elliptic relation in \cite[Theorem 1.3]{Borges}; here it is derived from the independently constructed retarded profile, without an a priori differentiability assumption. We assert that the particular profile selected by \eqref{eq:profile-int} solves \eqref{eq:elliptic-profile}; no uniqueness assertion for the elliptic equation in an unspecified function class or without boundary conditions is made.

\subsection{Step 3: Local logarithmic-phase expansion}
For each compact set $K_y\subset\R^3$ in $y$, \eqref{eq:timelike} gives $\phi(su,sy)=s^{-1}\Phi_\infty(y)+O_{K_y}(\e^2s^{-3/2})$ for large $s$. Define
\[
 c(y)=-2-\int_2^\infty\left(\phi(\sigma u,\sigma y)-\frac{\Phi_\infty(y)}{\sigma}\right)d\sigma+\Phi_\infty(y)\log 2.
\]
The integral converges locally uniformly. Then $\theta=s-\Phi_\infty\log s+c(y)+O_{K_y}(\e^2s^{-1/2})$. Setting $b_*=e^{-i\beta c}b_\infty$, \eqref{eq:bprofile} yields, locally uniformly in $y$,
\begin{equation}\label{eq:modprofile}
 \psi(su,sy)=s^{-3/2}S^{-1}(y)
 \sum_{\sigma=\pm1}e^{-i\sigma(s-\Phi_\infty(y)\log s)}P_\sigma^0 b_*(y)
 +O_{K_y}(\e s^{-2}).
\end{equation}
The constants in $O_{K_y}$ are uniform for $y\in K_y$ (and $0<\e\le\e_0$), not as $|v|\uparrow1$. This derived expansion explains the logarithmic phase, but is not a global modified scattering theorem in a weighted energy norm and does not address the null radiation field or the backward problem.

\subsection{Step 4: Exact norm growth and nonzero compact-data profiles}
For fixed $v$ strictly inside the velocity ball, \eqref{eq:timelike} proves pointwise convergence. By finite propagation $t\phi(t,tv)=0$ for $|v|>1$, and \eqref{eq:wavefinal} supplies an integrable squared majorant $C\e^2\mathbf1_{B_1}$. Dominated convergence applied to $|t\phi(t,tv)-w_\infty(v)|^2$ proves \eqref{eq:strong-rescaled}. Taking squared norms and changing variables yields
\[
 \lim_{t\to\infty}t^{-1}\|\phi(t)\|_2^2
 =\lim_{t\to\infty}\int_{B_1}|t\phi(t,tv)|^2\,dv
 =\int_{B_1}|w_\infty(v)|^2\,dv.
\]
This proves \eqref{eq:L2limit}. Also the homogeneous wave has $\sup_t\|\phi_{\mathrm{hom}}(t)\|_2\le\|\phi_0\|_2+\|\phi_1\|_{\dot H^{-1}}\lesssim\e$ by the Fourier formula and compact support, whereas the inhomogeneous part has $L^2$ norm at most $C\e^2t^{1/2}$ by \eqref{eq:wavefinal} and finite propagation. Thus \eqref{eq:L2upper} holds for every solution in the stated class.

We finish by proving the small-amplitude limit \eqref{eq:small-profile-limit} and its nonvanishing for a concrete compact Cauchy family. Choose $\chi\in C_c^\infty(B_1;\R)$ with $\int\chi\ne0$ and $\|\chi\|_{H^{N+2}}\le1$, and $|e_+|=1$ with $\beta e_+=e_+$. Use the family $(\psi_0,\phi_0,\phi_1)=(\e\chi e_+,0,0)$. Denote its limiting amplitude by $b_{\infty,\e}$. For the free Dirac solution $\psi_{\mathrm{lin}}$ with data $\chi e_+$, let $B_{\mathrm{lin}}(s,y)$ be the same normal-form amplitude with phase $s-2$ and free potential $0$. Its weighted limit $b_{\mathrm{lin}}$ exists by the linear versions of \eqref{eq:tail}--\eqref{eq:bprofile} (the free commuted charges are conserved). We claim that
\begin{equation}\label{eq:linear-limit}
 \lim_{\e\downarrow0}\|u(\e^{-1} b_{\infty,\e}-b_{\mathrm{lin}})\|_{L^\infty_y}=0.
\end{equation}
For a fixed $R\ge2$ and compact $K_y$, the relevant slab is $2\le t\le R\max_{y\in K_y}u(y)=:T_{R,K_y}$. On any fixed finite interval $[2,T_0]$, the zero initial wave and the bound $\|\psi_\e\|_{H^N}\lesssim\e$ give, by the wave Duhamel formula and the $H^N$ algebra estimate,
\[
 \sup_{2\le t\le T_0}
 (\|\phi_\e(t)\|_{H^{N+1}}+\|\partial_t\phi_\e(t)\|_{H^N})
 \le C_{T_0,N,\delta}\e^2.
\]
For the undifferentiated $L^2$ part on this finite interval, use $|\sin((t-\tau)|D|)/|D||\le t-\tau$. The free Dirac Duhamel formula for the difference, with zero initial difference and forcing $-\phi_\e\beta\psi_\e$, then gives
\[
 \sup_{2\le t\le T_0}\|\psi_\e(t)-\e\psi_{\rm lin}(t)\|_{H^N}
 \le C_{T_0,N,\delta}\e^3.
\]
The difference equation also bounds its time derivative in $H^{N-1}$ by $C_{T_0,N,\delta}\e^3$. Sobolev embedding and bounded coefficients on $[2,T_{R,K_y}]$ therefore give $C^1$ convergence of $\psi_\e/\e$ to $\psi_{\rm lin}$ on the compact portions needed by the first-order normal form. The phase tends to $R-2$ locally uniformly. Thus $B_\e(R)/\e\to B_{\mathrm{lin}}(R)$ locally uniformly. At fixed $s=R$ both amplitudes and their tangential corrections vanish outside $|y|\le(R^2-1)/(2R)$ by finite propagation. Taking $K_y$ to contain this fixed ball gives $\|u(B_\e(R)/\e-B_{\mathrm{lin}}(R))\|_\infty\to0$. Inequality \eqref{eq:tail} yields $\|u(b_{\infty,\e}-B_\e(R))\|_\infty\lesssim\e R^{-1/2}$ with constants independent of $\e$, and the analogous linear estimate is $O(R^{-1/2})$. In particular the triangle inequality gives, for every fixed $R\ge2$,
\[
 \limsup_{\e\downarrow0}\|u(\e^{-1}b_{\infty,\e}-b_{\rm lin})\|_\infty\lesssim R^{-1/2}.
\]
The implied constant is independent of $R$ and $\e$; first taking the small-amplitude limit at fixed $R$, then letting $R\to\infty$, proves \eqref{eq:linear-limit}.

We compute the entire free source, not only its value at the central ray. Put $\omega_\xi=\sqrt{1+|\xi|^2}$ and $\Pi_\sigma(\xi)=(I+\sigma(\alpha^a\xi_a+\beta)/\omega_\xi)/2$. With the convention $\widehat\chi(\xi)=\int e^{-ix\cdot\xi}\chi(x)\,dx$, Fourier inversion gives
\[
 \psi_{\rm lin}(su,sy)=(2\pi)^{-3}\sum_{\sigma=\pm1}
 \int e^{is(y\cdot\xi-\sigma u\omega_\xi)}e^{2i\sigma\omega_\xi}
       \Pi_\sigma(\xi)\widehat\chi(\xi)e_+\,d\xi .
\]
For each sign the unique critical point is $\xi_\sigma=\sigma y$. There the phase equals $-\sigma$, and its Hessian is $-\sigma(I-yy^{\mathsf T}/u^2)$, of absolute determinant $u^{-2}$ and signature $-3\sigma$. Stationary phase yields, locally uniformly in $y$,
\[
 s^{3/2}\psi_{\rm lin}(su,sy)
 =(2\pi)^{-3/2}u
 \sum_{\sigma=\pm1}e^{-i\sigma s+2i\sigma u-3\pi i\sigma/4}
          \Pi_\sigma(\sigma y)\widehat\chi(\sigma y)e_++o(1).
\]
For completeness, write $\varphi_\sigma(\xi;y)=y\cdot\xi-\sigma u\omega_\xi$ and fix $|y|\le R$. Its gradient is $y-\sigma u\xi/\omega_\xi$. Since $\inf_{|y|\le R}(u-|y|)>0$, there is $c_R>0$ such that, for all sufficiently large $|\xi|$ uniformly in $y$ and $\sigma$,
\[
 |\nabla_\xi\varphi_\sigma|\ge u\frac{|\xi|}{\omega_\xi}-|y|\ge c_R.
\]
On the remaining bounded frequency region, the gradient is bounded below away from a fixed small neighborhood of $\xi_\sigma=\sigma y$, by compactness and uniqueness of the critical point. The amplitude $e^{2i\sigma\omega_\xi}\Pi_\sigma(\xi)\widehat\chi(\xi)e_+$ is Schwartz, with all derivatives. After cutting off near the critical point, integrate by parts on the complementary region with
\[
 L=\frac{\nabla_\xi\varphi_\sigma\cdot\nabla_\xi}{is|\nabla_\xi\varphi_\sigma|^2},\qquad Le^{is\varphi_\sigma}=e^{is\varphi_\sigma}.
\]
The coefficients of $sL$ and their needed derivatives are bounded there uniformly for $|y|\le R$. Two integrations by parts give an $O_R(s^{-2})$ contribution to the original oscillatory integral, since the transposed operators act on Schwartz amplitudes; this is $o(1)$ after multiplication by $s^{3/2}$. The localized nondegenerate stationary-phase expansion has a uniform remainder by compactness of the parameter set and the lower bound on the Hessian determinant there. This justifies the stated locally uniform expansion. With $\mathfrak a=y_a\alpha^a$, the explicit matrix $S=(u+1-\mathfrak a)/\sqrt{2(u+1)}$ gives
\[
 S\Pi_+(y)e_+=\frac{\sqrt{u+1}}{\sqrt2\,u}e_+,
 \qquad
 S\Pi_-(-y)e_+=\frac{\mathfrak a e_+}{u\sqrt{2(u+1)}}.
\]
Indeed the spectral projector formulas give
\[
 \Pi_+(y)e_+=\frac{(u+1)e_++\mathfrak a e_+}{2u},\qquad
 \Pi_-(-y)e_+=\frac{(u-1)e_++\mathfrak a e_+}{2u}.
\]
Multiplying by $S$, using $\mathfrak a^2=|y|^2I=(u^2-1)I$, yields the displayed identities. The first vector lies in the positive rest eigenspace and the second in the negative rest eigenspace of $\beta$, by $\beta e_+=e_+$ and $\{\beta,\mathfrak a\}=0$. Also $|\mathfrak a e_+|^2=u^2-1$. The normal-form correction converges to zero as in the free version of \eqref{eq:tail}. Multiplying by $e^{i\beta(s-2)}S$ cancels the oscillations and gives
\[
 b_{\rm lin}(y)=(2\pi)^{-3/2}u\sum_{\sigma=\pm1}
 e^{2i\sigma(u-1)-3\pi i\sigma/4}
 S\Pi_\sigma(\sigma y)\widehat\chi(\sigma y)e_+ .
\]
The two rest eigenspaces are orthogonal. Since $\chi$ is real, $|\widehat\chi(-y)|=|\widehat\chi(y)|$; hence
\begin{equation}\label{eq:free-source-explicit}
\begin{aligned}
 F_{\rm lin}(y)&=b_{\rm lin}(y)^\dagger\beta b_{\rm lin}(y)\\
 &=(2\pi)^{-3}\left(\frac{u+1}{2}|\widehat\chi(y)|^2
              -\frac{u-1}{2}|\widehat\chi(-y)|^2\right)\\
 &=(2\pi)^{-3}|\widehat\chi(y)|^2\ge0 .
\end{aligned}
\end{equation}
In particular $F_{\rm lin}(0)>0$ by the choice of $\chi$. By \eqref{eq:linear-limit} and \eqref{eq:Fprofile},
\begin{equation}\label{eq:scaled-source-limit}
 \e^{-2}F_{\infty,\e}\longrightarrow F_{\rm lin}
 \quad\text{locally uniformly in }y,
 \qquad |\e^{-2}F_{\infty,\e}(y)|+|F_{\rm lin}(y)|\lesssim u(y)^{-2}.
\end{equation}
In particular the explicit free density is positive on a fixed neighborhood of zero and nonnegative everywhere. This sign property is asserted for the chosen real-envelope polarized family, not for arbitrary data or the nonlinear source.

Define the fixed linear-source wave profile by the retarded integral
\begin{equation}\label{eq:linear-wave-profile}
 w_{\rm lin}(v)=\frac1{4\pi}\int_0^1\!\int_{S^2}
 (1-\lambda)\mathbf1_{q>0}\,q^{-3/2}F_{\rm lin}(z/\sqrt q)\,d\omega\,d\lambda ,
 \qquad v\in B_1 ,
\end{equation}
where $q,z$ are as in \eqref{eq:profile-int}. For fixed $v\in B_1$ (indeed, on a compact velocity ball), the integrands for $\e^{-2}w_{\infty,\e}$ are bounded by the integrable kernel
$C(1-\lambda)\lambda^{-2}q^{-1/2}\mathbf1_{q>0}$ by \eqref{eq:scaled-source-limit}. Dominated convergence gives
$\e^{-2}w_{\infty,\e}(v)\to w_{\rm lin}(v)$ for each $|v|<1$. The bound
$\|\e^{-2}w_{\infty,\e}\|_{L^\infty(B_1)}\lesssim1$, already proved with a constant uniform in $\e$, also bounds $w_{\rm lin}$. Since $B_1$ has finite volume, a second application of dominated convergence yields
\[
 \|\e^{-2}w_{\infty,\e}-w_{\rm lin}\|_{L^2(B_1)}\longrightarrow0 .
\]
This argument does not exchange the limit $t\to\infty$ with the small-amplitude limit: the nonlinear profile is first constructed for each fixed $\e$, and its weighted source limit is then used in the retarded integral.

The retarded kernel in \eqref{eq:linear-wave-profile} is nonnegative, so $w_{\rm lin}\ge0$. At $v=0$, $q=2\lambda-1$ and $|z/\sqrt q|=(1-\lambda)/\sqrt{2\lambda-1}$ on $1/2<\lambda<1$. Taking a nontrivial interval of $\lambda$ sufficiently close to $1$ puts every angular direction in the region where $F_{\rm lin}>0$, with strictly positive kernel; thus $w_{\rm lin}(0)>0$. The profile is continuous on $B_1$: this follows from the same compact-velocity kernel argument as for \eqref{eq:profile-int}, or by changing the radial integration variable from $\lambda$ to $q$ near $q=0$ (see the continuity argument following \eqref{eq:profile-int}). Consequently $\|w_{\rm lin}\|_{L^2(B_1)}>0$. Strong convergence proves the norm statement in \eqref{eq:small-profile-limit}; hence $\|w_{\infty,\e}\|_2\ge c\e^2$ for all sufficiently small $\e$. Combining the bound with \eqref{eq:L2limit} and \eqref{eq:L2upper} gives the asserted two-sided growth as $t\to\infty$ for each such $\e$. The free wave flow is bounded in $L^2\times\dot H^{-1}$ by its Fourier formula, so scattering in that topology is impossible for this family. This completes the proof of Theorem \ref{thm:obstruction}.
\end{proof}

\section{Massive nullity: the scalar--pseudoscalar dichotomy}\label{sec:dichotomy}
Theorems \ref{thm:main} and \ref{thm:obstruction} establish the scalar-case dichotomy between differentiated and undifferentiated energies. We now explain its algebraic origin. The scalar and pseudoscalar couplings share the characteristic Dirac null structure, but differ in their interaction with the massive dispersion relation. We explain how this distinction is related to the frequency-localized estimates of Li \cite{LiDivCurl}, the pseudoscalar theorem of Dong--Li--Yuan \cite{DLY}, and the long-range asymptotics of the scalar system in \cite{Borges}. In addition to the spectral identities, we give an exact axial-current decomposition that turns the massive cancellation into a bound at the undifferentiated wave-energy level. None of the estimates used to establish Theorems \ref{thm:main}--\ref{thm:obstruction} relies on this section.

For the comparison only, take a general Dirac mass $m>0$, put $\gamma^5=i\gamma^0\gamma^1\gamma^2\gamma^3$, and write
\[
 B_S=\beta,\quad B_P=i\beta\gamma^5,\quad
 Q_S=\bar\psi\psi,\quad Q_P=\bar\psi i\gamma^5\psi,
 \qquad \mathcal D=i\gamma^\mu\partial_\mu.
\]
Both $B_S$ and $B_P$ are Hermitian. To keep the signs consistent with \eqref{eq:model} and \cite{DLY}, introduce the real constants $a,b$ in the comparison system
\begin{equation}\label{eq:mixed-model}
 \begin{cases}
 (\mathcal D-m)\psi=-\phi(aI+i b\gamma^5)\psi,\\
 -\Box\phi=aQ_S+bQ_P .
 \end{cases}
\end{equation}
The choices $(m,a,b)=(1,1,0)$ and $(1,0,1)$ give Case IV and Case III, respectively, of \cite{DLY}. Here $m$ always denotes the \emph{Dirac} mass; the boson mass is zero. We do not claim a new global-existence or asymptotic-completeness theorem for arbitrary mixtures in \eqref{eq:mixed-model}.

\subsection{Characteristic nullity versus massive spectral nullity}
The Clifford relations give
\[
 [\gamma^5,\alpha^j]=0,\qquad \{\gamma^5,\beta\}=0,
 \qquad \{B_S,\alpha^j\}=\{B_P,\alpha^j\}=0.
\]
Consequently, for a unit vector $\omega\in S^2$, the directional projections $P_\pm(\omega)=(I\pm\alpha\cdot\omega)/2$, and either $B=B_S$ or $B_P$,
\begin{equation}\label{eq:common-null}
 P_\pm(\omega)BP_\pm(\omega)=0,\qquad
 |z^\dagger B w|\le |P_+z||P_-w|+|P_-z||P_+w|.
\end{equation}
This is the common characteristic nullity behind the good-component estimates, and is distinct from the cancellation associated with the mass. The spinorial Lorentz corrections commute with $\gamma^5$, so the bilinear Leibniz identity in Lemma \ref{lem:LieAlgebra} also holds with $\bar U i\gamma^5 V$ in place of $\bar U V$. These shared properties alone do not provide the low-frequency estimate for the coupled wave.

\begin{proposition}[Mass-dependent spectral dichotomy]\label{prop:massive-null}
Let $H_m(\xi)=\alpha\cdot\xi+m\beta$, $\Lambda_m(\xi)=(m^2+|\xi|^2)^{1/2}$ and
$\Pi_\sigma^m(\xi)=(I+\sigma H_m(\xi)/\Lambda_m(\xi))/2$, $\sigma=\pm1$. Then
\[
 \{B_P,H_m(\xi)\}=0,\qquad \{B_S,H_m(\xi)\}=2mI.
\]
\begin{equation}\label{eq:massive-diagonal}
 \begin{aligned}
 \Pi_\sigma^m(\xi)B_P\Pi_\sigma^m(\xi)&=0,\\
 \Pi_\sigma^m(\xi)B_S\Pi_\sigma^m(\xi)
 &=\sigma\frac{m}{\Lambda_m(\xi)}\Pi_\sigma^m(\xi).
 \end{aligned}
\end{equation}
In particular, for any $\xi,\zeta\in\R^3$ and either sign,
\begin{equation}\label{eq:output-gain}
 \|\Pi_\sigma^m(\zeta)B_P\Pi_\sigma^m(\xi)\|_{\rm op}
 \le C\min\{1,|\xi-\zeta|/m\}.
\end{equation}
On $|\xi|,|\zeta|\lesssim K\ll m$ this gives the factor $K/m$. For the mixed matrix $B_{a,b}=aB_S+bB_P$, its equal-momentum same-branch part is exactly $a\sigma m\Pi_\sigma^m(\xi)/\Lambda_m(\xi)$.
\end{proposition}
\begin{proof}
The displayed anticommutators follow from the Clifford algebra. The first implies $B_P\Pi_\sigma=\Pi_{-\sigma}B_P$, and restricting the second to the range of $\Pi_\sigma$ gives the scalar identity in \eqref{eq:massive-diagonal}. Since the diagonal pseudoscalar term is zero,
\[
 \Pi_\sigma^m(\zeta)B_P\Pi_\sigma^m(\xi)
 =\Pi_\sigma^m(\zeta)B_P
       (\Pi_\sigma^m(\xi)-\Pi_\sigma^m(\zeta)).
\]
Differentiating $H_m/\Lambda_m$, with $\|H_m\|_{\rm op}=\Lambda_m$, gives
$\|\partial_{\xi_j}\Pi_\sigma^m\|_{\rm op}\le 1/m$. The mean-value bound and $\|B_P\|_{\rm op}=1$ give \eqref{eq:output-gain}. Linearity in $a,b$ proves the last assertion.
\end{proof}

Li \cite{LiDivCurl} develops this algebra in the free Dirac equation via spinorial balance laws and frequency localization. In his notation, the pseudoscalar matrix is $\beta\gamma^5$ instead of $i\beta\gamma^5$, which does not affect the norm estimates. We record the low-frequency branch of the bound, which is also an immediate consequence of \eqref{eq:output-gain}. If $f_{K,\sigma}$ and $g_{K,\sigma}$ are free Dirac solutions supported at spatial frequencies $|\xi|\lesssim K\ll m$ on the same branch $\sigma$, then
\begin{equation}\label{eq:li-bilinear}
 \|f_{K,\sigma}^\dagger B_P g_{K,\sigma}\|_{L^2([0,T]\times\R^3)}
 \lesssim T^{1/2}K^{5/2}/m\,
 \|f_{K,\sigma}(0)\|_2\|g_{K,\sigma}(0)\|_2 .
\end{equation}
Indeed the Fourier convolution for the product has symbol bounded by $CK/m$ on its support by \eqref{eq:output-gain}. Taking absolute values inside the convolution and applying Young's inequality and Plancherel gives the spatial $L^2$ bound by $CK/m$ times the Fourier $L^1$ norm of one spinor and the Fourier $L^2$ norm of the other. The former is bounded by $CK^{3/2}$ times its $L^2$ norm by Cauchy--Schwarz on the frequency ball. Free evolution preserves both the supports and $L^2$ norms; integrating in $t$ proves \eqref{eq:li-bilinear}. Li's spacetime estimates address more general interactions and time-frequency regimes; only the elementary low-frequency gain is needed for the present discussion. There is no corresponding universal factor for $B_S$ at low frequency, as seen already at $\xi=0$ in \eqref{eq:massive-diagonal}. This is a same-branch bound, not a uniform extra factor on all sign combinations or a pointwise-in-time estimate for the nonlinear solution; it is not claimed to be uniform as $m\downarrow0$.

For the Dirac--wave problem the output-frequency form $|\xi-\zeta|/m$ in \eqref{eq:output-gain} is especially pertinent: the wave propagator contains the low-frequency multiplier $|D|^{-1}$, $D=-i\nabla_x$. At the level of individual same-branch symbols this singularity is canceled in the pseudoscalar channel but not in the scalar channel. More precisely, in the free Dirac bilinear the time phase for the conjugate product has frequency $\sigma\Lambda_m(\xi)-\sigma'\Lambda_m(\zeta)$. For $\sigma=\sigma'$ and $\xi=\zeta$, both this frequency and the wave output $\xi-\zeta$ vanish; for $\sigma\ne\sigma'$ the frequency at equal momenta has magnitude $2\Lambda_m(\xi)\ge2m$. The latter interaction is not canceled algebraically, but is time-oscillatory. These symbol statements do not by themselves prove a nonlinear wave estimate. The next subsection provides an exact physical-space identity that also treats the opposite-branch contribution.

\subsection{Axial-current cancellation and the low-frequency wave norm}
Define the real axial current $J_5^\mu=\bar\psi\gamma^\mu\gamma^5\psi$. For every sufficiently regular solution of \eqref{eq:mixed-model},
\begin{equation}\label{eq:axial-current}
 \boxed{\quad \partial_\mu J_5^\mu=2(m-a\phi)Q_P+2b\phi Q_S.\quad}
\end{equation}
Indeed, set $M=mI-\phi(aI+i b\gamma^5)$. It is self-adjoint with respect to the Dirac pairing, $\beta M^\dagger\beta=M$. The adjoint equation gives $(\partial_\mu\bar\psi)\gamma^\mu=i\bar\psi M$. Using $\gamma^\mu\gamma^5=-\gamma^5\gamma^\mu$,
\[
 \partial_\mu J_5^\mu=i\bar\psi\{M,\gamma^5\}\psi
 =2(m-a\phi)Q_P+2b\phi Q_S.
\]
Thus, without dividing by the effective mass $m-a\phi$, we have
\begin{equation}\label{eq:axial-source}
 bQ_P=c_m(\partial_tJ_5^0+\partial_jJ_5^j)+\mathcal R_P,
 \qquad c_m=\frac{b}{2m},\qquad
 \mathcal R_P=\frac{b}{m}\phi(aQ_P-bQ_S).
\end{equation}
The divergence term supplies a derivative, and the remaining term is cubic. In the free case, the Fourier representation of \eqref{eq:axial-current} supplies a spacetime output frequency for every polarization, including the nonzero temporal frequency of opposite-branch products. The identity is not a new Clifford-algebra formula; its use here is to make the connection with the low-frequency wave norm explicit.

\begin{proposition}[Uniform zero-order wave norm of the pseudoscalar contribution]\label{prop:axial-wave}
Fix $m>0$ and real $a,b$. Suppose a smooth solution of \eqref{eq:mixed-model} on $[2,\infty)$ satisfies
\begin{equation}\label{eq:axial-hyp}
 \|\psi(t)\|_2\le M_0\e,\quad
 \|\psi(t)\|_\infty\le M_0\e t^{-3/2},\quad
 \|\phi(t)\|_\infty\le M_0\e t^{-1},\qquad 0<\e\le1.
\end{equation}
Let $\phi_P$ be the zero-data wave with source $bQ_P$, so that $\phi=\phi_{\rm hom}+\phi_S+\phi_P$, where $-\Box\phi_S=aQ_S$ with zero data and $\phi_{\rm hom}$ is the free wave from the original data. Then
\begin{equation}\label{eq:pseudo-L2}
 \sup_{t\ge2}\left(\|\phi_P(t)\|_2+
               \|\partial_t\phi_P(t)\|_{\dot H^{-1}}\right)\le C\e^2 .
\end{equation}
There exists a free wave $\phi_{P,+}$ with Cauchy data at $t=2$ in $L^2\times\dot H^{-1}$ such that
\begin{equation}\label{eq:pseudo-L2-scatter}
 \|\phi_P(t)-\phi_{P,+}(t)\|_2+
 \|\partial_t(\phi_P-\phi_{P,+})(t)\|_{\dot H^{-1}}
 \le C\e^2t^{-1/2}.
\end{equation}
Here $C$ depends on $m,a,b,M_0$. In particular, for the pure pseudoscalar channel ($a=0$), if the original wave data are in $L^2\times\dot H^{-1}$, the full undifferentiated wave norm is bounded, with scattering in the same topology. For a mixture with those data,
\begin{equation}\label{eq:only-scalar-growth}
 \left|\|\phi(t)\|_2-\|\phi_S(t)\|_2\right|
 \le C\e^2+\|\phi_0\|_2+\|\phi_1\|_{\dot H^{-1}}.
\end{equation}
This is a conditional estimate on any decaying solution, not an assertion that \eqref{eq:axial-hyp} has been proved for general mixed coupling.
\end{proposition}
\begin{proof}
Each $J_5^\mu$ is bounded by $C|\psi|^2$. By interpolation between $L^2$ and $L^\infty$ and by $\dot H^1\hookrightarrow L^6$ (with its dual $L^{6/5}\hookrightarrow\dot H^{-1}$),
\begin{align*}
 \|J_5^\mu(t)\|_2&\lesssim\|\psi(t)\|_\infty\|\psi(t)\|_2
 \lesssim\e^2t^{-3/2},\\
 \|J_5^\mu(t)\|_{\dot H^{-1}}+
 \|Q_S(t)\|_{6/5}+\|Q_P(t)\|_{6/5}
 &\lesssim\|\psi(t)\|_{12/5}^2
 \lesssim\|\psi(t)\|_2^{5/3}\|\psi(t)\|_\infty^{1/3}\\
 &\lesssim\e^2t^{-1/2},\\
 \|\mathcal R_P(t)\|_{\dot H^{-1}}&\lesssim_{m,a,b}
 \|\phi(t)\|_\infty\|\psi(t)\|_{12/5}^2\lesssim\e^3t^{-3/2}.
\end{align*}
First, on each finite time interval the ordinary zero-data retarded wave with source $bQ_P$ belongs to $\mathcal X_0=L^2\times\dot H^{-1}$ in its Cauchy state: $Q_P\in L^1_{\rm loc}(dt;\dot H^{-1})$ by the preceding interpolation bound and the free-wave Duhamel estimate. The same statement holds for the scalar source $aQ_S$. This justifies the decomposition in this topology at finite times, without assuming a uniform bound. Use the corrected state $F=\phi_P$, $G=\partial_t\phi_P-c_m J_5^0$. Then by \eqref{eq:axial-source},
\[
 \partial_t\begin{pmatrix}F\\G\end{pmatrix}
 =\begin{pmatrix}0&1\\\Delta&0\end{pmatrix}
       \begin{pmatrix}F\\G\end{pmatrix}
 +\begin{pmatrix}c_m J_5^0\\c_m\partial_jJ_5^j+\mathcal R_P\end{pmatrix}.
\]
We use the wave group on $\mathcal X_0=L^2\times\dot H^{-1}$, with norm
$(\|F\|_2^2+\||D|^{-1}G\|_2^2)^{1/2}$. This group is unitary, as is seen by conjugating to the standard sine--cosine evolution of $(F,|D|^{-1}G)$. Since
$\|\partial_jJ_5^j\|_{\dot H^{-1}}\lesssim\sum_j\|J_5^j\|_2$, the inhomogeneous state source has norm $O(\e^2t^{-3/2})$ in $\mathcal X_0$. The corrected initial state $(0,-c_m J_5^0(2))$ belongs to that space and has norm $O(\e^2)$. Writing $Y=(F,G)$, $\mathcal U_0$ for this free group, and $\mathcal G$ for the displayed inhomogeneous state source, define
\[
 Y_+=Y(2)+\int_2^\infty\mathcal U_0(2-\tau)\mathcal G(\tau)\,d\tau\in\mathcal X_0.
\]
This is the Cauchy state of the free pseudoscalar scattering wave at $t=2$. The Duhamel estimate gives uniform boundedness and a tail of size $O(\e^2t^{-1/2})$ for $Y(t)-\mathcal U_0(t-2)Y_+$. Returning to the physical state adds only $c_mJ_5^0(t)$ in the second component, bounded by $C\e^2t^{-1/2}$ in $\dot H^{-1}$. This proves \eqref{eq:pseudo-L2} and \eqref{eq:pseudo-L2-scatter}. Finally the free wave estimate $\|\phi_{\rm hom}(t)\|_2\le\|\phi_0\|_2+\|\phi_1\|_{\dot H^{-1}}$ and the triangle inequality prove \eqref{eq:only-scalar-growth}.
\end{proof}

When $a=0$, $b=m=1$, the hypotheses \eqref{eq:axial-hyp} hold by \cite[Theorem 1.3]{DLY} for the sufficiently small smooth compact-data subclass satisfying their weighted initial-data assumption; compactly supported $L^2$ wave velocity is in $\dot H^{-1}$ by the same Sobolev duality. Thus Proposition \ref{prop:axial-wave} supplies a direct zero-order estimate complementing their higher-order normal-form proof. It does not recover their full commuted energy hierarchy or their improved pointwise wave bound. It does show exactly why the pseudoscalar part of a mixture cannot itself cause an unbounded undifferentiated wave $L^2$ norm under \eqref{eq:axial-hyp}. Any such growth would have to come from the scalar source, which may of course depend on both coupling parameters through the spinor evolution.

There is also an immediate rescaled formulation. In compact subsets of the open future timelike cone, under \eqref{eq:axial-hyp},
\begin{equation}\label{eq:weak-pseudo}
 T^3 bQ_P(T\tau,Tz)\longrightarrow0
 \qquad\text{in }\mathcal D'_{\tau,z},\quad T\to\infty .
\end{equation}
In fact, multiplying \eqref{eq:axial-source} by $T^3$ under the rescaling gives
\[
 T^{-1}c_m\partial_{(\tau,z)_\mu}
     [T^3 J_5^\mu(T\tau,Tz)]
       +T^3\mathcal R_P(T\tau,Tz).
\]
The bracket is locally bounded by $C\e^2$, and the last term by $C\e^3/T$ on any fixed compact subset of the cone. Pairing against a compactly supported test function proves \eqref{eq:weak-pseudo} with local distributional error $O(T^{-1})$. Therefore, whenever a mixed solution additionally has a local rescaled wave limit and a scalar-source limit as in Section \ref{sec:asymptotic}, the leading rescaled wave equation contains only the scalar contribution. No assertion of existence of these limits for arbitrary $(a,b)$ is needed for \eqref{eq:weak-pseudo}.

\subsection{The spin-frame interpretation and long-range phase}
The conjugacy linking the spectral mechanism to the hyperboloidal one is explicit. At a timelike ray $(t,x)=(su,sy)$ a stationary point of the free phase $x\cdot\xi-\sigma t\Lambda_m(\xi)$ is $\xi_\sigma=\sigma my$. If $z_0\in\mathrm{ran}\,\Pi_\sigma^m(\xi_\sigma)$ is a spinor, then
$\beta z_0=\sigma (uI-\mathfrak a)z_0=\sigma S^2z_0$. Since $S^{-1}\beta=\beta S$, this gives
\begin{equation}\label{eq:rest-conjugacy}
 \beta Sz_0=\sigma Sz_0.
\end{equation}
The equally polarized massive Fourier modes at the stationary momenta thus become the mass eigenspaces $P_\sigma^0=(I+\sigma\beta)/2$ in the local rest frame. Moreover, $[\gamma^5,S]=0$ and $S\beta S=\beta$, so for $B=B_S,B_P$ one has $(S^{-1})^\dagger B S^{-1}=B$. In particular
\[
 s^3 Q_S=A^\dagger\beta A,\qquad s^3 Q_P=A^\dagger B_P A,
 \qquad A=s^{3/2}S\psi(su,sy).
\]
For any solution of \eqref{eq:mixed-model}, the uncommuted spin-frame equation following from Proposition \ref{prop:T} is
\begin{equation}\label{eq:mixed-frame}
 i\dsy A=m\beta A+s^{-1}\Tr A-\phi(a\beta+bB_P)A.
\end{equation}
Because $\{B_P,\beta\}=0$, the pseudoscalar potential is off-diagonal with respect to the rest-energy eigenspaces; the scalar potential has a diagonal part that survives the removal of free oscillations. Concretely, put $C(s,y)=e^{ims\beta}A(s,y)$ and $C_\pm=P_\pm^0 C$. The following identities are exact, with no convergence assumption:
\begin{align}
 s^3Q_S&=|C_+|^2-|C_-|^2,\\
 s^3Q_P&=2\operatorname{Re}\big(e^{2ims}C_+^\dagger B_P C_-\big).
 \label{eq:ray-pseudo}
\end{align}
For a linear solution with smooth localized data the amplitudes converge on compact velocity sets after the free oscillations are removed. For the scalar nonlinear solution, one must also remove the logarithmic phase, as proved in \eqref{eq:bprofile} and \eqref{eq:modprofile}; this phase commutes with $\beta$ and leaves the first identity unchanged. If both branches are present, the second expression may have an oscillatory term of size $s^{-3}$: it is not generally a pointwise gain for $|Q_P|$. It is the absence of a nonoscillatory leading source, together with control of the oscillatory contribution (for instance \eqref{eq:axial-source}), that is relevant to the wave equation.

The connection with the Dirac phase can also be seen directly in \eqref{eq:mixed-frame}. For a timelike scalar potential of order $s^{-1}$, its diagonal part $-a\phi\beta$ can accumulate a logarithmic phase in the two modes; multiplication by $e^{ims\beta}$ turns the off-diagonal pseudoscalar potential into a term with frequencies $\pm2m$. To conclude linear or modified scattering for mixtures one would have to establish the corresponding normal-form remainder estimates and integrability. For $m=a=1$, $b=0$, Section \ref{sec:asymptotic} already proves the specific phase $s-\Phi_\infty(y)\log s$ and its nonoscillatory scalar source $F_\infty$, consistent with the wave-packet profiles of \cite{Borges}. For pure pseudoscalar coupling the stronger result of linear Dirac scattering is known from \cite[Theorem 1.3]{DLY}, not inferred solely from \eqref{eq:ray-pseudo}.

\subsection{Normal forms and the difference in observable decay}
The same Clifford relation is reflected in the second-order equation. For the pure scalar model ($a=1,b=0$), applying $\mathcal D+m$ to the Dirac equation gives
\[
 (\mathcal D^2-m^2)\psi
 =-i\gamma^\mu(\partial_\mu\phi)\psi
       -2m\phi\psi+\phi^2\psi.
\]
For the pure pseudoscalar model ($a=0,b=1$), instead,
\[
 (\mathcal D^2-m^2)\psi
 =-i(\mathcal D\phi)\gamma^5\psi+\phi^2\psi.
\]
Here $\mathcal D\phi=i\gamma^\mu\partial_\mu\phi$ is a matrix coefficient. The undifferentiated quadratic mass term cancels because $\{\gamma^\mu,\gamma^5\}=0$. This calculation explains the related structural advantage for the spinor; our scalar proof, in contrast, retains the first-order equation. On the wave side Dong--Li--Yuan \cite[Section 4.2, Lemma 4.4, (4.9), p.~33]{DLY}, using the normal form of Bachelot \cite{Bachelot}, replace the pseudoscalar quadratic source by derivative null terms and higher-order errors. In their notation $\Upsilon=i\gamma^0\gamma^5=B_P$, the correction in Lemma 4.4 is $\widetilde\phi=\phi+\frac14\psi^\dagger B_P\psi$, and (4.9) takes the form
\[
 -\Box\widetilde\phi=\tfrac12(N_1+N_2+N_3),
\]
with $N_1,N_2,N_3$ defined in (4.8) on p.~32. In Remark 4.5 on p.~33 they explain that the transformed pseudoscalar source consists of higher-order terms and a quadratic null form, whereas the analogous transformation for Case IV leaves the slowly decaying term $Q_0(\psi,\gamma^0\psi)$ in their notation. In particular the rates stated there for the respective $L^2$ source estimates are $t^{-5/2}$ and $t^{-3/2}$. Our first-order treatment and forward obstruction address this scalar difficulty without assuming that an analogous pseudoscalar normal form exists. In the journal version, \cite[Theorem 1.3, p.~4, (1.16)]{DLY} gives, in addition to (1.17)--(1.18),
\[
 |\phi_P^{\rm full}(t,x)|\lesssim\e(t+r)^{-1}
                                      \langle t-r\rangle^{-1/2},
\]
where $\phi_P^{\rm full}$ denotes the full field in the pure pseudoscalar model, not just its zero-data part. For each compact velocity ball, this implies $t\phi_P^{\rm full}(t,tv)\to0$ with the rate $O_\rho(\e t^{-1/2})$. Their uniform $L^2$ theorem is a separate estimate; it is not obtained merely by integrating the displayed pointwise bound, especially near the cone.

For scalar coupling, Theorem \ref{thm:obstruction} gives $t\phi(t,tv)\to w_\infty(v)$ and can have $\|w_\infty\|_2>0$. The scalar source drives a nonzero timelike wave profile sustained on a region of volume comparable to $t^3$, at amplitude $t^{-1}$. Hence its $L^2$ norm grows like $t^{1/2}$ for the data constructed there. In the pure pseudoscalar case the nonoscillatory same-branch term is absent, and the DLY decay bound excludes this leading timelike wave profile. Proposition \ref{prop:axial-wave} gives an alternative mechanism for the zero-order estimate, under the stated decay hypotheses, without requiring the sharper wave pointwise bound. The contrast is summarized in Table \ref{tab:dichotomy}.

\begin{table}[htbp]
\centering\small\renewcommand{\arraystretch}{1.2}
\caption{Common characteristic nullity and the distinct massive long-time mechanisms. The algebraic rows apply to $m>0$; the nonlinear full-solution rows concern $m=1$, with scalar assertions from Theorem \ref{thm:obstruction} and pure pseudoscalar conclusions from \cite[Theorem 1.3, p.~4, (1.16)--(1.18)]{DLY}.}
\label{tab:dichotomy}
\begin{tabularx}{\linewidth}{@{}>{\raggedright\arraybackslash}p{.24\linewidth}>{\raggedright\arraybackslash}X>{\raggedright\arraybackslash}X@{}}
\toprule
Property & Scalar ($B_S=\beta$) & Pseudoscalar ($B_P=i\beta\gamma^5$)\\\midrule
Characteristic nullity & $P_\pm(\omega) B_SP_\pm(\omega)=0$ & $P_\pm(\omega) B_PP_\pm(\omega)=0$\\
Massive diagonal symbol & $\sigma m\Pi_\sigma^m/\Lambda_m$ & zero\\
Low-frequency same branch & no universal $K/m$ factor & additional $K/m$ factor (Li)\\
Leading rest-frame interaction & diagonal difference of branch densities & off-diagonal oscillatory terms\\
Timelike wave behavior & $t^{-1}w_\infty(x/t)$; can be nonzero & $O_\rho(t^{-3/2})$ on compact velocity balls (DLY)\\
Undifferentiated wave $L^2$ & may grow as $t^{1/2}$ & bounded (DLY; also Proposition \ref{prop:axial-wave} under decay hypotheses)\\
Dirac asymptotics & local logarithmic phase (Section \ref{sec:asymptotic}) & linear scattering (DLY)\\
\bottomrule
\end{tabularx}
\end{table}

In summary, the shared characteristic cancellation alone does not separate the two couplings, whereas the additional massive cancellation identified in the frequency-space estimates of \cite{LiDivCurl} removes the diagonal source which survives in the scalar Dirac--wave equation. The first-order spin frame and the axial-current decomposition give complementary physical-space descriptions of this distinction. The uniform pseudoscalar estimates of \cite{DLY} and the scalar obstruction proved in Section \ref{sec:asymptotic} thus reflect different leading interactions. The axial-current decomposition explains this dichotomy directly at the level of the wave's zero-order energy. For mixed coupling the exact identities \eqref{eq:massive-diagonal}, \eqref{eq:axial-source}, and \eqref{eq:mixed-frame} identify the scalar coefficient $a$ as the source of the diagonal symbol; Proposition \ref{prop:axial-wave} proves the conditional separation of the pseudoscalar contribution at the level of the zero-order wave norm under \eqref{eq:axial-hyp}. This does not classify the nonlinear mixed dynamics. A complete nonlinear forward and backward scattering theory for those mixtures, including possible special data for which the scalar profile vanishes, remains beyond the scope of the present work.

\section{Concluding remarks}
The scalar Dirac--wave system exhibits a coexistence of uniform high-order physical energy, differentiated wave scattering, and growth in an undifferentiated low-frequency norm. The source of this coexistence is the separation of two roles of the massive spinor: the real potential acts on its phase, while the diagonal quadratic source drives a nonoscillatory wave profile. The exact spinorial current and the first-order tangential correction make these mechanisms accessible in a single hyperboloidal forward argument. The explicit compact-data obstruction, including the nonzero small-amplitude coefficient, rules out extending the full pseudoscalar estimate to the scalar model with the undifferentiated wave norm included. The combination of loss-free decay, uniform high-order physical energies and the sharp forward Cauchy-data obstruction gives a quantitative resolution of this energy question, independently of a backward scattering theory.

The massive spectral identities and the axial-current calculation identify a structural reason for the distinct behavior in the two channels. In particular Proposition \ref{prop:axial-wave} isolates the bounded pseudoscalar wave contribution under quantitative decay assumptions, even in the presence of scalar coupling. The present analysis does not establish a global mixed-channel theory, bounded unrenormalized Lorentz-commuted spinor energies, or asymptotic completeness. Natural further questions are to extend the direct spin-frame argument to noncompact data, to control derivatives of the renormalized profile up to the cone, and to determine the optimal regularity and phase-corrected energy hierarchy. These questions are logically separate from the scalar energy and growth results established here.

\appendix
\section{Matrix calculation for the spin frame}\label{app:matrix}
Here we give two matrix identities used in Lemma \ref{lem:spinSob} and Proposition \ref{prop:T}. Let $h_0=u+1$ and $\mathfrak a=y_a\alpha^a$. Differentiating \eqref{eq:S} gives
\[
 \partial_{y_a}S=\frac{(y_a/u)I-\alpha^a}{\sqrt{2h_0}}
 -\frac{y_a}{2uh_0}S ,
 \qquad
 \partial_{y_a}S^{-1}=\frac{(y_a/u)I+\alpha^a}{\sqrt{2h_0}}
 -\frac{y_a}{2uh_0}S^{-1}.
\]
Multiplication and $\{\mathfrak a,\alpha^a\}=2y_aI$ imply the identities
\begin{align*}
 S\alpha^a S^{-1}&=u\alpha^a-\frac{y_a\mathfrak a}{h_0}-\tfrac12[\mathfrak a,\alpha^a],\\
 S\partial_{y_a}S^{-1}&=\tfrac12\alpha^a+\Gamma_a-\frac{y_a\mathfrak a}{2uh_0}.
\end{align*}
Since $(\partial_{y_a}S)S^{-1}=-S\partial_{y_a}S^{-1}$ and
$h_0\Gamma_a=-[\mathfrak a,\alpha^a]/4$, it follows that
\[
 u(\partial_{y_a}S)S^{-1}+\tfrac12 S\alpha^a S^{-1}
 =-u\Gamma_a-\tfrac14[\mathfrak a,\alpha^a]=\Gamma_a .
\]
This is precisely \eqref{eq:gaugeBoostProof} after differentiating the rescaled spinor. Also $\Gamma_a^\dagger=-\Gamma_a$.

Finally, using $\partial_{y_a}u=y_a/u$ and
$u^{-1}V^a=u^{-1}\alpha^a+y_a\mathfrak a/(uh_0)$, one computes
\[
 \sum_a\partial_{y_a}(u^{-1}V^a)
 =\left(-\frac1{u^3}+\frac4{uh_0}
 -\frac{(u^2-1)(2u+1)}{u^3h_0^2}\right)\mathfrak a
 =\frac{2\mathfrak a}{u(u+1)}.
\]
This proves \eqref{eq:divV} in the precise measure $dy/u$ and completes the connection and divergence calculations.

\section{Growth-exponent identities}\label{app:indices}
The relevant gaps, expressed in units of $\delta$, are
\begin{equation*}
 \begin{array}{ll}
 p^2-j^2-k^2=2jk & (j,k\ge1,\ j+k=p),\\[2pt]
 p^2-(j+2)^2-k^2=2j(k-2)-4&(j\ge1,\ k\ge4,\ j+k=p).
 \end{array}
\end{equation*}
For the latter, with $j+k=p$ and $1\le j\le p-4$, the concave quadratic $2j(p-j-2)-4$ is minimized at an endpoint. Its two endpoint values are $2(p-5)$ and $4(p-5)$, so the minimum is $2(p-5)$ for every $p\ge5$. For $j+k<p$, the gaps only increase. The formulas are elementary but the boundary case $p=5$ must not be silently described as having a strict margin. At low orders, $a_1+a_1=2\delta<a_2=4\delta$ and $a_1+a_2=5\delta<a_3=9\delta$. With $\delta=1/(8N^2)$, all estimates involving up to two high-order powers have worst exponent $2a_N=1/4$, safely below the $s^{-1}$ time-integrability threshold when accompanied by $s^{-2}$.

\section*{Acknowledgements}
The author would like to thank Ms. Wenya Yang, a former master's student supervised by the author, for her preliminary calculations and helpful discussions on this project. The author was partially supported by the National Natural Science Foundation of China (Grant No. 12101543), the Natural Science Foundation of Jiangsu Province of China (Grant No. BK20210786), the Jiangsu Provincial Double--Innovation Doctor Program (Grant No. JSSCBS20211061), and the ``Golden Phoenix of the Green City Yang Zhou'' program for excellent PhDs (Grant No. YZLYJFJH2021YXBS073).

\section*{Declaration of generative AI use}
During the preparation of this manuscript, ChatGPT (OpenAI) was used to assist with a forward physical-space construction of the obstruction in Section~\ref{sec:asymptotic}, manuscript organization, literature searches, reference checks, proof review and clarification, English-language editing and LaTeX preparation. The author has reviewed and verified the final manuscript and takes responsibility for its accuracy, integrity and originality before submission.


\begin{thebibliography}{99}
\bibitem{Bachelot} A. Bachelot, \emph{Probl\`eme de Cauchy global pour des syst\`emes de Dirac-Klein-Gordon}, Ann. Inst. H. Poincar\'e Phys. Th\'eor. \textbf{48} (1988), no. 4, 387--422. \url{https://www.numdam.org/item/AIHPA_1988__48_4_387_0/}.
\bibitem{BH} I. Bejenaru and S. Herr, \emph{On global well-posedness and scattering for the massive Dirac--Klein--Gordon system}, J. Eur. Math. Soc. \textbf{19} (2017), no. 8, 2445--2467. \href{https://doi.org/10.4171/JEMS/721}{doi:10.4171/JEMS/721}.
\bibitem{Borges} V. Borges, \emph{Modified scattering and asymptotic completeness for a massive Dirac-wave system in dimension three}, arXiv:2611.18854v1 [math.AP], 13 November 2026. \url{https://arxiv.org/abs/2611.18854v1}.
\bibitem{CDLZ} Y. Cai, S. Dong, K. Li and J. Zhao, \emph{Global existence and asymptotics for the Dirac--Klein--Gordon system with a class of large data}, J. Math. Phys. \textbf{67} (2026), no. 10, 101501. \href{https://doi.org/10.1063/5.0340015}{doi:10.1063/5.0340015}.
\bibitem{CH} T. Candy and S. Herr, \emph{Transference of bilinear restriction estimates to quadratic variation norms and the Dirac--Klein--Gordon system}, Anal. PDE \textbf{11} (2018), no. 5, 1171--1240. \href{https://doi.org/10.2140/apde.2018.11.1171}{doi:10.2140/apde.2018.11.1171}.
\bibitem{CHMajorana} T. Candy and S. Herr, \emph{On the Majorana condition for nonlinear Dirac systems}, Ann. Inst. H. Poincar\'e C Anal. Non Lin\'eaire \textbf{35} (2018), no. 6, 1707--1717. \href{https://doi.org/10.1016/j.anihpc.2018.02.001}{doi:10.1016/j.anihpc.2018.02.001}.
\bibitem{CL} X. Chen and H. Lindblad, \emph{Asymptotics and scattering for wave Klein-Gordon systems}, Commun. Partial Differ. Equ. \textbf{48} (2023), no. 9, 1102--1147. \href{https://doi.org/10.1080/03605302.2023.2263205}{doi:10.1080/03605302.2023.2263205}.
\bibitem{CB} Y. Choquet-Bruhat, \emph{Solutions globales des \'equations de Maxwell-Dirac-Klein-Gordon (masses nulles)}, C. R. Acad. Sci. Paris S\'er. I Math. \textbf{292} (1981), no. 2, 153--158.
\bibitem{DFS} P. D'Ancona, D. Foschi and S. Selberg, \emph{Null structure and almost optimal local regularity for the Dirac-Klein-Gordon system}, J. Eur. Math. Soc. \textbf{9} (2007), no. 4, 877--899. \href{https://doi.org/10.4171/JEMS/100}{doi:10.4171/JEMS/100}.
\bibitem{DLY} S. Dong, K. Li and X. Yuan, \emph{Global solution to the 3D Dirac--Klein--Gordon system with uniform energy bounds}, Calc. Var. Partial Differential Equations \textbf{62} (2023), no. 5, article 146. \href{https://doi.org/10.1007/s00526-023-02489-4}{doi:10.1007/s00526-023-02489-4}.
\bibitem{DW} S. Dong and Z. Wyatt, \emph{Stability of a coupled wave-Klein-Gordon system with quadratic nonlinearities}, J. Differential Equations \textbf{269} (2020), no. 9, 7470--7497. \href{https://doi.org/10.1016/j.jde.2020.05.019}{doi:10.1016/j.jde.2020.05.019}.
\bibitem{DMZ} S. Duan, Y. Ma and W. Zhang, \emph{Conformal-type energy estimates on hyperboloids and the wave-Klein-Gordon model of self-gravitating massive fields}, Commun. Anal. Mech. \textbf{15} (2023), no. 2, 111--131. \href{https://doi.org/10.3934/cam.2023007}{doi:10.3934/cam.2023007}.
\bibitem{HIS} S. Herr, M. Ifrim and M. Spitz, \emph{Modified scattering for the three dimensional Maxwell--Dirac system}, Ann. PDE \textbf{12} (2026), article 14. \href{https://doi.org/10.1007/s40818-026-00242-6}{doi:10.1007/s40818-026-00242-6}.
\bibitem{IT} M. Ifrim and D. Tataru, \emph{Testing by wave packets and modified scattering in nonlinear dispersive PDE's}, Trans. Amer. Math. Soc. Ser. B \textbf{11} (2024), 164--214. \href{https://doi.org/10.1090/btran/148}{doi:10.1090/btran/148}.
\bibitem{IP} A. D. Ionescu and B. Pausader, \emph{On the global regularity for a wave-Klein-Gordon coupled system}, Acta Math. Sin. (Engl. Ser.) \textbf{35} (2019), no. 6, 933--986. \href{https://doi.org/10.1007/s10114-019-8413-6}{doi:10.1007/s10114-019-8413-6}.
\bibitem{LM} P. G. LeFloch and Y. Ma, \emph{The global nonlinear stability of Minkowski space for self-gravitating massive fields. The wave-Klein-Gordon model}, Comm. Math. Phys. \textbf{346} (2016), 603--665. \url{https://arxiv.org/abs/1507.01143}.
\bibitem{LiDivCurl} J.-Y. Li, \emph{Spinorial div-curl structure and bilinear null-form estimates for Dirac equations}, arXiv:2608.00477v1 [math.AP], 1 August 2026. \url{https://arxiv.org/abs/2608.00477v1}.
\bibitem{LZAsym} J.-Y. Li and Y. Zang, \emph{Asymptotic properties of the spinor field and the application to nonlinear Dirac models}, Int. Math. Res. Not. IMRN (2021), no. 13, 9609--9647. \href{https://doi.org/10.1093/imrn/rnaa335}{doi:10.1093/imrn/rnaa335}.
\bibitem{LZVF} J.-Y. Li and Y. Zang, \emph{A vector field method for some nonlinear Dirac models in Minkowski spacetime}, J. Differential Equations \textbf{273} (2021), 58--82. \href{https://doi.org/10.1016/j.jde.2020.11.043}{doi:10.1016/j.jde.2020.11.043}.
\bibitem{Shatah} J. Shatah, \emph{Normal forms and quadratic nonlinear Klein-Gordon equations}, Comm. Pure Appl. Math. \textbf{38} (1985), no. 5, 685--696. \href{https://doi.org/10.1002/cpa.3160380516}{doi:10.1002/cpa.3160380516}.
\bibitem{WangCritical} X. Wang, \emph{On global existence of 3D charge critical Dirac-Klein-Gordon system}, Int. Math. Res. Not. IMRN (2015), no. 21, 10801--10846. \href{https://doi.org/10.1093/imrn/rnv010}{doi:10.1093/imrn/rnv010}.
\bibitem{Zhang} Q. Zhang, \emph{Global stability of the Dirac--Klein--Gordon system in two and three space dimensions}, Calc. Var. Partial Differential Equations \textbf{63} (2024), article 198. \href{https://doi.org/10.1007/s00526-024-02803-8}{doi:10.1007/s00526-024-02803-8}.
\end{thebibliography}
\end{document}